\documentclass[11pt,a4paper]{article}
\usepackage[T1]{fontenc}
\usepackage{lmodern}
\usepackage{amsmath,amssymb,amsthm,mathtools}
\usepackage{microtype}
\usepackage{geometry}
\usepackage{enumitem}
\usepackage{hyperref}
\usepackage{xcolor}
\usepackage{tikz}
\usetikzlibrary{calc}

\hypersetup{colorlinks=true,linkcolor=blue!50!black,citecolor=blue!50!black,urlcolor=blue!50!black}
\newtheorem{theorem}{Theorem}[section]
\newtheorem{lemma}[theorem]{Lemma}
\newtheorem{proposition}[theorem]{Proposition}
\newtheorem{corollary}[theorem]{Corollary}
\theoremstyle{definition}
\newtheorem{definition}[theorem]{Definition}
\newtheorem{example}[theorem]{Example}
\newtheorem{remark}[theorem]{Remark}
\newcommand{\ZZ}{\mathbb Z}

\newcommand{\CC}{\mathbb C}
\newcommand{\cD}{\mathcal D}
\newcommand{\cH}{\mathcal H}

\newcommand\AAA{A}
\newcommand\XX{X}
\newcommand\MM{M}
\newcommand{\supp}{\operatorname{supp}}
\newcommand{\Span}{\operatorname{span}}
\newcommand{\wt}{\operatorname{wt}}

\newcommand{\POA}{\operatorname{POA}}
\newcommand{\PG}{\operatorname{PG}}
\newcommand{\one}{\mathbf 1}

\newcommand{\leP}{\preccurlyeq}
\newcommand{\preP}{\prec}

\newcommand{\OAsize}{\cdot }
\newcommand{\wP}{\operatorname{wt}_{\scriptscriptstyle P}}
\definecolor{turquoise}{RGB}{0,150,160}
\newcommand\DK[2][blue]{{\bf\boldmath\color{#1}[DK: #2]}}

\title{\bf Poset Orthogonal Arrays as Algebraic Designs\\ in Multigraphs
\thanks{The work of R. Wu was supported by the National Natural Science Foundation of China (No. 12401683), and the Natural Science Foundation of Anhui Province (No. 2408085QA026).  The work of M. Shi was supported by the National Natural Science Foundation of China (Nos. 12471490 and 12401683). The work of D. Krotov was supported within the framework of the state contract of the Sobolev Institute of Mathematics,
project FWNF-2026-0011.}
}
\author{
Rongsheng Wu\thanks{Center for University Mathematics Teaching, School of Mathematical Sciences, Anhui University, Hefei, China, e-mail: {\tt wrs2510@163.com}},
Minjia Shi\thanks{Key Laboratory of Intelligent Computing Signal Processing, Ministry of Education, School of Mathematical Sciences, Anhui University, Hefei, China, e-mail: {\tt smjwcl.good@163.com}},
Denis S. Krotov\thanks{{Sobolev Institute of Mathematics, Novosibirsk, Russia}, {e-mail: {\tt dk@ieee.org}}},
Ferruh \"Ozbudak\thanks{{Faculty of Engineering and Natural Sciences, Sabanc{\i} University, {\.I}stanbul, Turkey, e-mail: {\tt ferruh.ozbudak@sabanciuniv.edu}}}
}
\date{}
\begin{document}
\maketitle
\vspace{-1.5em}
\begin{abstract}
We study orthogonal arrays whose uniformity conditions are indexed by downsets of a finite poset $P$ on the set of coordinates $\{1,...,n\}$.
For an alphabet of size $q\geq 2$, we construct a translation-invariant multigraph $\Gamma(P,q)$ in which these arrays are precisely algebraic designs.
We determine its spectrum, derive Rao-type bounds from poset-metric anticodes, and obtain a poset version of the
Bierbrauer--Friedman bound. The latter recovers the known dual Plotkin bound for disjoint chains of equal length and also applies to unequal chains and
general posets. In particular, equality is characterized by completely regular codes of covering radius~$1$ in $\Gamma(P,q)$.
For additive arrays over prime-power alphabets, we give equivalent equality criteria in terms of dual codes of a prescribed constant poset weight and
weighted subspace partitions. Finally, projective-geometric and finite-field constructions, together with explicit examples, provide arrays attaining the bound, including examples for chains of unequal lengths and
for a poset that is not the union of disjoint chains.
\end{abstract}

\section{Introduction}

An orthogonal array (OA) of strength $t$ is an array in which every selection of $t$ columns contains each possible $t$-tuple equally often.
These arrays
connect the design of experiments with coding theory and combinatorial designs, for instance, see \cite{HSS99}. A basic problem is to
determine how many rows are needed to achieve a prescribed strength $t$.
Lower bounds on this number provide necessary conditions for existence, while their equality cases identify arrays of minimum size.

A generalization of the concept of an OA is the classical ordered orthogonal array (OOA), which requires uniformity on initial
segments within blocks of coordinates. These coordinate sets are
the downsets of a poset consisting of disjoint chains.
OOAs have been studied through their connections with $(t,m,s)$-nets, coding-theoretic constructions, and association schemes \cite{BES02,MS99}.
Lawrence~\cite{Law96} and Mullen and Schmid~\cite{MuSch96} proved that a $(t,m,s)$-net in base $b$ exists if and only if there exists an OOA with $b^m$ rows and strength $m-t$ on $s$ chains of length $m-t$ over an alphabet of size $b$; digital nets correspond to linear OOAs. For digital nets constructed from global function fields, see \cite{NO02}.
More general coordinate orders arise in the theory of poset metrics \cite{BGL95}. In this setting, the distance between two words is
the size of the downset generated by the coordinates in which they
differ. OAs defined by uniform projections onto downsets of an arbitrary poset have also been considered in the study of poset codes \cite{BP10}.

The association-scheme approach places codes and OAs in a common algebraic framework \cite{D73,MT09}.
For ordered arrays, this approach yields a MacWilliams-type theorem and linear programming bounds \cite{MS99}.
Further bounds have been obtained using the multivariate Krawtchouk polynomials that describe the eigenvalues of the ordered Hamming scheme \cite{BP07,BP09}.
Recent extensions to multivariate $Q$-polynomial association schemes
also include applications to OAs \cite{SWS26}.
Classical explicit lower bounds on array size include the Rao inequalities \cite{R47} and the Bierbrauer--Friedman (BF) inequality \cite{B95,F92}.
In the ordered setting, the generalized Rao bound was established in \cite{MS99a}, while
a dual Plotkin bound for disjoint chains of equal length was obtained by linear programming in \cite{MV07}.
These results provide a basis for studying arrays with prescribed projection conditions.
A recent multigraph approach realizes mixed-level ordinary OAs as algebraic designs \cite{KOP25} in weighted Cartesian products of complete graphs (see also \cite{Martin99} for another approach related to association schemes). It yields
a mixed-level BF bound and characterizes equality in terms of completely regular codes of covering radius one.
For additive arrays whose alphabet sizes are powers of the same prime, equality is further described through multispreads.
This connects array bounds with graph spectra and multifold partitions of finite vector spaces.

Motivated by these developments, we seek a common spectral framework for arrays defined by arbitrary finite posets.
We construct a multigraph in which the poset array conditions coincide with those of algebraic designs,
simultaneously for all strengths. The construction works for
every integer alphabet size $q\ge2$ and requires neither linearity nor a finite field.
Within this framework, we derive Rao-type bounds using poset-metric
anticodes and establish a poset BF bound,
together with a characterization of equality through completely regular codes. For additive arrays over prime-power alphabets,
we give equivalent equality criteria involving a prescribed constant poset weight in the dual code and weighted multifold
partitions of a finite vector space.
We also provide a finite-geometric family and explicit examples attaining the bound, including examples for chains of unequal lengths and for a poset
with other relations. The finite-field construction extends to arbitrary extension degree and chain length up to that degree, with an explicit distribution of the dual block weights.

Comparing our approach with representations of orthogonal
arrays and related structures through association schemes
(see, e.g., \cite{BP07,MS99,MT09,SWS26}),
it is worth emphasizing a trade-off between the amount
of algebraic information retained and the simplicity
of the resulting spectral structure.
The association-scheme approach preserves fine distinctions between pairs of words, providing powerful tools such as MacWilliams identities and linear programming bounds. However, even for classical ordered and mixed-level arrays, natural association schemes may involve a large number of relations and require multivariate polynomial descriptions. As the coordinate structure becomes less regular, this level of detail can make explicit computations increasingly difficult.
We take a complementary approach: instead of retaining all these distinctions, we assign suitable multiplicities to the edges of a single translation-invariant graph so that the relevant coordinate constraints are encoded on a single spectral scale. In this way, different aspects of the underlying structure
can be encoded on a single spectral scale, with the number
of distinct eigenvalues growing only linearly with the
dimension of the space, as illustrated by mixed-level
orthogonal arrays~\cite{KOP25} and, in the present paper, by arrays
associated with arbitrary posets. Although this sacrifices some of the finer algebraic structure of association schemes, it allows us to obtain uniform spectral bounds for arrays defined by a wide variety of posets.

The paper is organized as follows. Section~2 introduces poset orthogonal arrays and the characters of the ambient group,
which serve as eigenfunctions throughout the paper. Section~3 gives the multigraph construction, its spectrum, and the mixed-level
extension. Section~4 develops the anticode and Rao-type bounds.
Section~5 proves the poset BF bound, characterizes the additive arrays
attaining it, and gives constructions and examples. Section~6 concludes the paper.

Our main results are
Lemma~\ref{lem:uniform} and Corollary~\ref{cor:OA-code}
(treatment of POAs in terms of orthogonality to character spaces and
linear POAs in terms minimum poset weight of dual codes),
Theorem~\ref{thm:main} (the equivalence between POAs and algebraic designs in a related multigraph, this theorem is new even in the classical OOA case),
Theorem~\ref{thm:poset-rao} (Rao-type bounds for even and odd strengths),
Theorem~\ref{thm:BF} (the poset BF bound and its equality cases),
Theorem~\ref{thm:additive-equality} (the characterization of additive arrays attaining the bound),
and Proposition~\ref{prop:longer-chains} (a finite-field construction of ordered orthogonal arrays attaining the bound).

\section{Preliminaries}\label{sec:2}

Let $P=([n],\leP)$ be a finite partially ordered set (poset) with $[n]=\{1,\ldots,n\}$. A \emph{downset} $D\subseteq[n]$ is a subset such that
$j\in D$ and $i\leP j$ imply $i\in D$. Set
\[
\begin{aligned}
\cD(P)&=\{D\subseteq[n]:D\text{ is a downset of }P\},\\
  \cD_k(P)&=\{D\in\cD(P):|D|=k\},\\
  \cD_{\le k}(P)&=\{D\in\cD(P):|D|\le k\}
  \quad(0\le k\le n).
\end{aligned}
\]
For an arbitrary subset $S\subseteq[n]$, write
\[
  \langle S\rangle_P=\{i\in[n]: i\leP j\text{ for some }j\in S\},
\]
and let $\wt_P(S)=|\langle S\rangle_P|$. Indeed, the set $\langle S\rangle_P$ is the smallest downset containing $S$, and $\wt_P(S)$ is the \emph{poset weight} of $S$ \cite{BGL95}.
For a downset $D$, let $\max(D)$ denote the set of maximal elements of $D$ with respect to $\leP$, with $\max(\varnothing)=\varnothing$.
The principal filter generated by $i$ is $U_i=\{j\in[n]:i\leP j\}.$
The following elementary identities
will be used repeatedly:
\begin{align}\label{eq:union-identity0}
\langle S \rangle_P
=\{i\in[n]:U_i\cap S\ne\varnothing\},
\\\label{eq:union-identity}
  \wt_P(S)=\bigl|\{i\in[n]:U_i\cap S\ne\varnothing\}\bigr|.
\end{align}

Fix any integer $q\ge2$.
For a multiset $C$ of words in $\ZZ_q^n$, let $f_C:\ZZ_q^n\to\ZZ_{\ge0}$ be its multiplicity function, and let the size $|C|$ be the sum of $f_C$ over all distinct elements of~$C$.
A multiset $C$ is \emph{simple} if it has no repeated words, that is, $f_C=\mathbf1_C$ is the indicator function of a set.
We also write $[k]_q=(q^k-1)/(q-1)$ for every nonnegative integer $k$, and $\wt_H(\textbf{x})=|\supp(\textbf{x})|$ for the Hamming weight of $\textbf{x}\in \ZZ_q^n$, where $\supp(\textbf{x})=\{j\in[n]:x_j\ne0\}$.

\begin{definition}\label{def:ooa}
For $t\in\{0,\ldots,n\}$, we call $C$ a \emph{poset orthogonal array} (POA) with parameters
$\POA(M,P,q,t)$ (we will also write $\POA(\cdot,P,q,t)$ when $M$ is not specified or is not important) if $|C|=M$ and for each downset $D$ of cardinality
$|D|\le t$ and each $\textbf{a}\in \ZZ_q^D$
\[
  \sum_{\textbf{x}\in \ZZ_q^n:\,\textbf{x}|_D=\textbf{a}} f_C(\textbf{x})=\frac{|C|}{q^{|D|}}.
\]
In this case, we say that $C$ has \emph{strength}~$t$.
The \emph{exact strength} of $C$ is the largest $t$ for which this holds.
\end{definition}

One may equivalently impose this condition only for downsets of size exactly $t$, since every smaller downset is contained in one of size $t$.
For an antichain $P$, Definition~\ref{def:ooa} reduces to the usual definition of an OA, see \cite{HSS99}.
When $P$ is a disjoint union of chains of equal length, it reduces to the classical definition of an OOA \cite{MS99}.

For $\textbf{a}\in \ZZ_q^n$, let $\wP(\textbf{a})=\wt_P(\supp(\textbf{a}))=|\langle\supp(\textbf{a})\rangle_P|$ be the \emph{poset weight} of the word $\textbf{a}$.
Let $\CC^{\ZZ_q^n}$ denote the complex vector space of all functions from $\ZZ_q^n$ to $\CC$, equipped with the inner product
\[
\langle f,g\rangle
=\sum_{\textbf{x}\in \ZZ_q^n}f(\textbf{x})\overline{g(\textbf{x})},
\]
where $f,g\in\CC^{\ZZ_q^n}$. As in \cite{KOP25}, the eigenfunctions we need are the characters of the group $\ZZ_q^n$. Let $\omega=\exp(2\pi\mathrm{i}/q)$, and for $\textbf{a}=(a_1,...,a_n)\in \ZZ_q^n$ define
\begin{equation}\label{eq:character}
\chi_\textbf{a}(\textbf{x})=\omega^{\sum_{j=1}^n a_jx_j},\ \ \ \textbf{x}=(x_1,...,x_n)\in \ZZ_q^n.
\end{equation}
Then $\chi_\textbf{a}(\textbf{x}+\textbf{y})=\chi_\textbf{a}(\textbf{x})\chi_\textbf{a}(\textbf{y})$ and $\chi_\textbf{a}(\textbf{x})$ {essentially} depends {only on the values of~$\textbf{x}$} in $\supp(\textbf{a})$.
For $a\in \ZZ_q$, we have
\begin{equation}\label{eq:character-sum}
\sum_{x\in \ZZ_q}\omega^{ax}=
\begin{cases}
q,&a=0,\\
0,&a\ne0.
\end{cases}
\end{equation}
Since $\chi_\textbf{a}\overline{\chi_\textbf{b}}=\chi_{\textbf{a}-\textbf{b}}$, it follows from~\eqref{eq:character-sum} that $\langle\chi_\textbf{a},\chi_\textbf{b}\rangle=q^n$ if $\textbf{a}=\textbf{b}$ and $0$ otherwise, so the $q^n$ characters form an orthogonal basis of $\CC^{\ZZ_q^n}$.
More generally, for $U\subseteq[n]$, summing over the words supported in $U$ and factorizing over the coordinates in $U$, we obtain from~\eqref{eq:character-sum}
\begin{equation}\label{eq:subspace-sum}
\sum_{\substack{\textbf{z}\in \ZZ_q^n\\\supp(\textbf{z})\subseteq U}}\chi_\textbf{a}(\textbf{z})
=\prod_{j\in U}\Bigl(\sum_{z\in \ZZ_q}\omega^{a_jz}\Bigr)
=\begin{cases}
q^{|U|},&U\cap\supp(\textbf{a})=\varnothing,\\
0,&U\cap\supp(\textbf{a})\ne\varnothing.
\end{cases}
\end{equation}
For $k=0,1,\ldots,n$, define
\begin{equation}\label{eq:E-k}
  \cH_k=\Span\{\chi_\textbf{a}:\textbf{a}\in \ZZ_q^n,\ \wP(\textbf{a})=k\}.
\end{equation}
The characters form an orthogonal basis, so $\CC^{\ZZ_q^n}=\cH_0\oplus\cH_1\oplus\cdots\oplus\cH_n$ is an orthogonal direct sum. Since $\wP(\textbf{a})=0$ if and only if $\textbf{a}=\textbf{0}$, we have $\cH_0=\Span\{\one_{\ZZ_q^n}\}$.

The following lemma expresses the uniformity conditions of a POA as orthogonality conditions on its multiplicity function.

\begin{lemma}\label{lem:uniform}
For $t\in \{0,\ldots,n\}$, a multiset $C$ is a $\POA(\OAsize,P,q,t)$ if and only if
\[
  f_C\perp\cH_1\oplus\cdots\oplus\cH_t.
\]
\end{lemma}
\begin{proof}
Let $D$ be a downset of $P$ with $|D|\le t$. For $\textbf{y}\in \ZZ_q^D$, let $g_D(\textbf{y})=\sum_{\textbf{x}\in \ZZ_q^n:\,\textbf{x}|_D=\textbf{y}}f_C(\textbf{x})$ be the number of words of $C$ whose restriction to $D$ equals $\textbf{y}$.
If $\supp(\textbf{a})\subseteq D$, then $\chi_\textbf{a}(\textbf{x})$ depends only on $\textbf{x}|_D$, and grouping the words of $\ZZ_q^n$ according to their restriction to $D$ gives
\begin{equation}\label{eq:fourier-restriction}
\langle f_C,\chi_\textbf{a}\rangle
=\sum_{\textbf{y}\in \ZZ_q^D}g_D(\textbf{y})\,\omega^{-\sum_{j\in D}a_jy_j}.
\end{equation}
The functions $\textbf{y}\mapsto\omega^{\sum_{j\in D}a_jy_j}$, $\textbf{a}\in \ZZ_q^D$, are the characters of the group $\ZZ_q^D$, and they form an orthogonal basis of $\CC^{\ZZ_q^D}$ by the same argument as above. The constant functions on $\ZZ_q^D$ are the multiples of the trivial character.
Hence, $g_D$ is constant, that is, every $\textbf{y}\in \ZZ_q^D$ occurs exactly $|C|/q^{|D|}$ times, if and only if the right-hand side of~\eqref{eq:fourier-restriction} vanishes for every nonzero $\textbf{a}\in \ZZ_q^D$.
Thus, the projection of $C$ onto $D$ is uniform if and only if $\langle f_C,\chi_\textbf{a}\rangle=0$ for every nonzero $\textbf{a}\in \ZZ_q^n$ with $\supp(\textbf{a})\subseteq D$.

Finally, since $\langle\supp(\textbf{a})\rangle_P$ is the smallest downset containing
$\supp(\textbf{a})$, the set $\supp(\textbf{a})$ is contained in a downset of size at most $t$
if and only if $\wP(\textbf{a})\le t$.
It follows that $C$ is a $\POA(\OAsize,P,q,t)$ if and only if $\langle f_C,\chi_\textbf{a}\rangle=0$ whenever
$1\le \wP(\textbf{a})\le t$.
By~(\ref{eq:E-k}), this is precisely the condition $f_C\perp\cH_1\oplus\cdots\oplus\cH_t$.
\end{proof}

\begin{corollary}\label{cor:OA-code}
Let $P$ be a poset on $[n]$ and $t\in\{0,\ldots,n\}$.
Let $\mathbb F$ be be a finite commutative ring with identity.
A linear code $C\subset \mathbb F^n$ is a $\POA(\cdot,P,|\mathbb F|,t)$
if and only if all nonzero codewords of its dual $C^\perp$
have $P$-weight more than~$t$.
\end{corollary}
\begin{proof}
For any downset $D$ of size $t$, the projection of $C$ onto the coordinates in $D$ is a linear map
$C\to\mathbb F^D$.
Since all nonempty fibers of a linear map have the same size, the POA condition is equivalent to the
surjectivity of this map for every such~$D$.
The map is not surjective if and only if its image has a nonzero orthogonal vector, or, equivalently,
$C^\perp$ contains a nonzero word supported on~$D$.
As a word has $P$-weight at most~$t$ if and only if its support is contained in some downset of size~$t$, the result follows.
\end{proof}

\section{The multigraph and its spectrum}\label{sec:3}

{Below, $G$ is a finite, connected, undirected, loopless, $d$-regular multigraph.}
Let $\theta_0>\theta_1>\cdots>\theta_h$ be the distinct eigenvalues of the adjacency matrix of $G$, with eigenspaces $\mathcal S_0,\ldots,\mathcal S_h$ in $\CC^{V(G)}$.
Since $G$ is connected and $d$-regular, $\theta_0=d$ and $\mathcal S_0$ consists of the constant functions.
Following \cite{D73} and~\cite[Definition~1.39]{KP:Ch1}, for $t\in \{0,\ldots,h\}$, a multiset~$C$ of vertices of~$G$ is called an \emph{algebraic $t$-design} in~$G$ if its multiplicity function~$f_C$ is orthogonal to $\mathcal S_1\oplus\cdots\oplus\mathcal S_t$.

Now let $P$ be a poset on $[n]$. Let
\begin{equation}\label{eq:r-B}
u_i=|U_i|\quad(i\in[n]),\qquad u=\max_{i\in[n]}u_i.
\end{equation}
For $\textbf{z}\in \ZZ_q^n$, define
\begin{equation}\label{eq:edge-multiplicity}
 m_P(\textbf{z})=\sum_{\substack{i\in[n]\\\supp(\textbf{z})\subseteq U_i}}
              q^{u-u_i}\quad
              \text{if $\textbf{z}\ne\textbf0$},\ {\rm and}\ m_P(\textbf{0})=0.
\end{equation}
Readily, $m_P(\textbf{z})$ is a nonnegative integer.
Let $\Gamma(P,q)$ be the  multigraph on~$\ZZ_q^n$
with the multiplicity whose adjacency matrix~$T$ has $T_{\textbf{x},\textbf{y}}=m_P(\textbf{y}-\textbf{x})$ for $\textbf{x}\ne \textbf{y}$ and $T_{\textbf{x},\textbf{x}}=0$; see Fig.~\ref{f:}
for one of the simplest examples
of $\Gamma(P,q)$.

\def\vecX{3,0}
\def\vecY{1,1.4}
\def\vecZ{0,3}
\def\offset{0.08}
\def\scale{1}
\begin{figure}
\noindent\mbox{}\hfill
\begin{tikzpicture}[
    node/.style={circle, draw=blue!80, fill=blue!20, thick,
                 inner sep=2pt, minimum size=7mm},
    triple/.style={ultra thick, green!75!black},      
    double/.style={thick, blue},           
    single/.style={thick, black},          
    axis/.style={thick, black, ->}         
]

\coordinate (000) at (0,0);
\coordinate (100) at ($\scale*(\vecX)$);        
\coordinate (010) at ($\scale*(\vecY)$);        
\coordinate (001) at ($\scale*(\vecZ)$);        
\coordinate (110) at ($\scale*(\vecX) + \scale*(\vecY)$);  
\coordinate (101) at ($\scale*(\vecX) + \scale*(\vecZ)$);  
\coordinate (011) at ($\scale*(\vecY) + \scale*(\vecZ)$);  
\coordinate (111) at ($\scale*(\vecX) + \scale*(\vecY) + \scale*(\vecZ)$);

\newcommand{\drawparallel}[4]{%
    \pgfmathanglebetweenpoints{\pgfpointanchor{#1}{center}}
                              {\pgfpointanchor{#2}{center}}
    \let\angle=\pgfmathresult

    \pgfmathsetmacro{\perpangle}{\angle + 90}

    \foreach \i in {1,...,#3} {
        \pgfmathsetmacro{\shift}{(\i - (#3+1)/2) * \offset}
        \coordinate (start\i) at ($(#1) + \shift*(\perpangle:1)$);
        \coordinate (end\i) at ($(#2) + \shift*(\perpangle:1)$);
        \draw[#4] (start\i) -- (end\i);
    }
}


\drawparallel{010}{110}{7}{triple}
\drawparallel{000}{010}{3}{double}
\drawparallel{100}{110}{3}{double}
\drawparallel{000}{110}{3}{double}
\drawparallel{010}{100}{3}{double}
\drawparallel{000}{100}{7}{triple}

\drawparallel{000}{001}{1}{single}
\drawparallel{010}{011}{1}{single}
\drawparallel{100}{101}{1}{single}
\drawparallel{110}{111}{1}{single}

\drawparallel{000}{101}{1}{single}
\drawparallel{010}{111}{1}{single}
\drawparallel{001}{100}{1}{single}
\drawparallel{011}{110}{1}{single}

\drawparallel{000}{011}{1}{single}
\drawparallel{100}{111}{1}{single}
\drawparallel{001}{010}{1}{single}
\drawparallel{101}{110}{1}{single}

\drawparallel{000}{111}{1}{single}
\drawparallel{001}{110}{1}{single}
\drawparallel{010}{101}{1}{single}
\drawparallel{011}{100}{1}{single}

\drawparallel{011}{111}{7}{triple}
\drawparallel{001}{011}{3}{double}
\drawparallel{101}{111}{3}{double}
\drawparallel{001}{111}{3}{double}
\drawparallel{011}{101}{3}{double}
\drawparallel{001}{101}{7}{triple}

\node[node] at (000) {000};
\node[node] at (001) {100};
\node[node] at (010) {010};
\node[node] at (011) {110};
\node[node] at (100) {001};
\node[node] at (101) {101};
\node[node] at (110) {011};
\node[node] at (111) {111};
\end{tikzpicture}\hfill\mbox{}
 \caption{The graph $\Gamma(1{\preP} 2{\preP} 3,2)$, $m_P(001)=7$, $m_P(01?)=3$, $m_P(1??)=1$.
}\label{f:}
\end{figure}
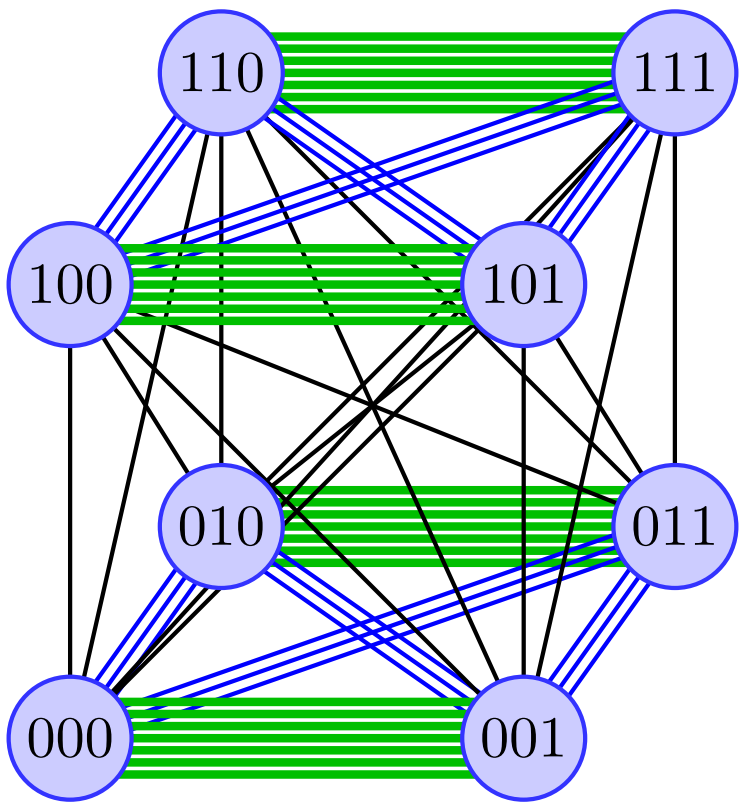

\begin{theorem}\label{thm:main}
For every finite poset $P$ on $[n]$ and every integer $q\ge2$,
$\Gamma(P,q)$ is a connected, loopless, undirected regular multigraph.
Its degree is
\begin{equation}\label{eq:degree}
 d 
   =q^u \sum_{i=1}^n(1-q^{-u_i}).
\end{equation}
For $k=0,1,\ldots,n$, the subspace $\cH_k$ defined in \eqref{eq:E-k} is the eigenspace of $\Gamma(P,q)$ with eigenvalue
\begin{equation}\label{eq:eigenvalues}
  \theta_k=d-q^u k.
\end{equation}
Moreover, for every $t\in \{0,\ldots,n\}$, a multiset $C\subseteq \ZZ_q^n$ is a $\POA(\OAsize,P,q,t)$ if and only if $C$ is an algebraic
$t$-design in $\Gamma(P,q)$, i.e., $f_C$ is orthogonal to
the eigenspaces corresponding to $\theta_1,\ldots,\theta_t$.
\end{theorem}

\begin{proof}
By the definition, $m_P(\textbf{0})=0$ and $m_P(\textbf{z})=m_P(-\textbf{z})$.
Thus, $\Gamma(P,q)$ is loopless and undirected. For each $i\in[n]$, exactly $q^{u_i}-1$ nonzero words $\textbf{z}\in \ZZ_q^n$ satisfy $\supp(\textbf{z})\subseteq U_i$. Hence, every vertex has degree
\[
\begin{aligned}
d
=\sum_{\textbf{z}\in \ZZ_q^n}m_P(\textbf{z})
=\sum_{i=1}^n
  {q^{u-u_i}}\bigl(q^{u_i}-1\bigr)
 =q^u\sum_{i=1}^n\bigl(1-q^{-u_i}\bigr),
\end{aligned}
\]
and the graph is regular.
For each $j\in[n]$, the standard unit vector $\textbf{e}_j$ has support $\{j\}\subseteq U_j$, so $m_P(\textbf{e}_j)>0$.
Since $\textbf{e}_1,\ldots,\textbf{e}_n$ generate the additive group $\ZZ_q^n$, the graph is connected.

Let $\textbf{a}\in \ZZ_q^n$. Since $T_{\textbf{x},\textbf{y}}=m_P(\textbf{y}-\textbf{x})$ and $\chi_\textbf{a}(\textbf{x}+\textbf{z})=\chi_\textbf{a}(\textbf{x})\chi_\textbf{a}(\textbf{z})$, we have
\[
(T\chi_\textbf{a})(\textbf{x})
=\sum_{\textbf{z}\in \ZZ_q^n}m_P(\textbf{z})\chi_\textbf{a}(\textbf{x}+\textbf{z})
=\theta(\textbf{a})\chi_\textbf{a}(\textbf{x}),
\]
where $\theta(\textbf{a})=\sum_{\textbf{z}\in \ZZ_q^n}m_P(\textbf{z})\chi_\textbf{a}(\textbf{z})$. Thus, every character $\chi_{\textbf a}$ is an eigenfunction  of~$\Gamma(P,q)$ with eigenvalue
$\theta(\textbf a)$. By~\eqref{eq:edge-multiplicity},
\[
\begin{aligned}
\theta(\textbf{a})
&=
\sum_{i=1}^n q^{u-u_i}
\!\!\!
\sum_{\substack{\textbf{z}\in \ZZ_q^n\setminus\{\textbf{0}\}\\\supp(\textbf{z})\subseteq U_i}}
\!\!\!\!\!
\chi_\textbf{a}(\textbf{z})
\stackrel{\eqref{eq:subspace-sum},\eqref{eq:union-identity0}}=
\sum_{i\in\langle\supp(\textbf{a})\rangle_P} q^{u-u_i}\cdot(-1)
+\!\!\!
\sum_{i\not\in\langle\supp(\textbf{a})\rangle_P}
\!\!\!q^{u-u_i}\cdot\bigl(q^{u_i}-1\bigr)
\\
&=q^u \bigl( n-\wP(\textbf{a})\bigr)-\sum_{i=1}^n q^{u-u_i}
\stackrel{\eqref{eq:degree}}=
q^u \bigl(n-\wP(\textbf{a})\bigr)-(q^un-d)=d-q^u \wP(\textbf{a}).
\end{aligned}
\]
Hence, $T$ acts on each $\mathcal H_k$ as multiplication by $\theta_k=d-q^u k$, and $\CC^{\ZZ_q^n}=\cH_0\oplus\cdots\oplus\cH_n$ by Section~\ref{sec:2}.

Each $\mathcal H_k$ is nonzero: starting with the empty set
and repeatedly adding a minimal element of the remaining poset produces a downset $D$ of any prescribed size $k$.
For such a downset, every word $\textbf{a}$ with $\supp(\textbf{a})=D$ satisfies $\wP(\textbf{a})=|D|=k$, so $\chi_\textbf{a}\in\mathcal H_k$.
Since  the values $\theta_k=d-q^u k$ are distinct,
$\mathcal H_k$ is exactly the eigenspace corresponding to $\theta_k$, and these are all the eigenvalues of~$T$, listed in decreasing order.

Finally, Lemma~\ref{lem:uniform} shows that $C$ is a $\operatorname{POA}(\OAsize,P,q,t)$
if and only if
\[
f_C\perp\mathcal H_1\oplus\cdots\oplus\mathcal H_t,
\]
which is precisely the
condition that $C$ is an algebraic $t$-design in $\Gamma(P,q)$.
\end{proof}

\begin{remark}\label{rem:field}
Neither a field nor linearity is used anywhere. The entry $T_{\textbf{x},\textbf{y}}$ depends only on the set of coordinates in which $\textbf{x}$ and $\textbf{y}$ differ, and the uniformity conditions in Definition~\ref{def:ooa} do not use any algebraic structure on~$\ZZ_q$.
Hence, the additive group
$\ZZ_q$ is convenient for naming translations and characters, but any bijection between two alphabets of size $q$, applied in every coordinate, preserves both the array conditions and the multigraph.
In particular, the construction can use \emph{any} finite abelian group of
order $q$ in each coordinate, and the characters of that group replace those of $\ZZ_q$ in the proof of Theorem~\ref{thm:main}.
\end{remark}

\begin{proposition}\label{prop:multiplicities}
For the multigraph $\Gamma(P,q)$ defined above, the eigenvalue
$\theta_k=d- q^u k$ has multiplicity
\begin{equation}\label{eq:multiplicities}
  \mu_k=\sum_{D\in\cD_k(P)}
       (q-1)^{|\max(D)|}q^{k-|\max(D)|},
       \ \ k=0,\ldots,n.
\end{equation}
\end{proposition}
\begin{proof}
By Theorem~\ref{thm:main} and \eqref{eq:E-k}, $\mu_k=\dim\cH_k$ is the number of words $\textbf{a}\in \ZZ_q^n$ with $\wP(\textbf{a})=k$. Since exactly $(q-1)^{|S|}$ words of $\ZZ_q^n$ have support $S$,
\begin{equation}\label{eq:mu-sum}
\mu_k=\sum_{S\subseteq[n]:\,\wt_P(S)=k}(q-1)^{|S|}.
\end{equation}
Group the sets $S$ according to the downset $D=\langle S\rangle_P$, which has size $\wt_P(S)=k$.
Fix a downset $D$. If $\langle S\rangle_P=D$, then $S\subseteq D$, and every $m\in\max(D)$ satisfies $m\leP j$ for some $j\in S\subseteq D$, which forces $m=j\in S$.
Conversely, if $\max(D)\subseteq S\subseteq D$, then $D=\langle\max(D)\rangle_P\subseteq\langle S\rangle_P\subseteq D$.
Hence, $\langle S\rangle_P=D$ if and only if
$\max(D)\subseteq S\subseteq D$. Summing over such $S$ gives
\[
 \sum_{\max(D)\subseteq S\subseteq D}(q-1)^{|S|}
 =(q-1)^{|\max(D)|}\sum_{T\subseteq D\setminus\max(D)}(q-1)^{|T|}
 =(q-1)^{|\max(D)|}\,q^{|D|-|\max(D)|}.
\]
Summing over downsets of size $k$ proves the formula.
\end{proof}

The proof above also shows that
\begin{equation}\label{eq:words-with-downset}
\bigl|\{\textbf{a}\in \ZZ_q^n:\langle\supp(\textbf{a})\rangle_P=D\}\bigr|=(q-1)^{|\max(D)|}\,q^{|D|-|\max(D)|}
\end{equation}
for every downset $D$.

We next illustrate the above construction and spectral formulas for several special posets, including antichains, chains,
disjoint unions of chains, and a poset that is not a disjoint union of chains.

\begin{example}[antichain]\label{ex:antichain}
If $P$ is an antichain, then $U_i=\{i\}$ for every $i\in[n]$, so $u=1$.
By (\ref{eq:edge-multiplicity}), the edge multiplicity is then
\[
m_P(\textbf{z})=
\begin{cases}
1, & \operatorname{wt}_H(\textbf{z})=1,\\
0, & \operatorname{wt}_H(\textbf{z})>1.
\end{cases}
\]
Thus, $\Gamma(P,q)$ is the ordinary Hamming graph $H(n,q)$.
By Theorem~\ref{thm:main} and Proposition~\ref{prop:multiplicities}, its degree is $d=n(q-1)$, and its eigenvalues and corresponding
multiplicities are
\[
\theta_k=n(q-1)-qk,
\ \
\mu_k=\binom{n}{k}(q-1)^k,
\]
where $k=0,1,\ldots,n.$
\end{example}

\begin{example}[chain]\label{ex:chain}
For the chain $1 \preP \cdots \preP n$, we have $U_i=\{i,\,i+1,\,\ldots,\,n\}$ and
$u=n$. For $\textbf{z}\ne\textbf{0}$, the condition $\supp(\textbf{z})\subseteq U_i$ implies $i\le\min\supp(\textbf{z})$, so
\[
 m_P(\textbf{z})=\sum_{i=1}^{\min\supp(\textbf{z})}q^{i-1}
   =\frac{q^{\min\supp(\textbf{z})}-1}{q-1}
\]
(see Fig.~\ref{f:}). The multigraph with these
Consequently, we have
\[
 d=nq^n-[n]_q \ \ {\rm and}\ \ \theta_k=d-q^n k.
\]
The only downset of size $k\ge1$ is $\{1,\ldots,k\}$, whose unique maximal element is $k$. Hence, $\mu_0=1$ and $\mu_k=(q-1)q^{k-1}$ for $1\le k\le n$.
The poset weight of a nonempty set $S$ is its largest element $\max S$.
\end{example}

\begin{example}[union of chains]\label{ex:unequal-length}
Let $P$ be the disjoint union of chains $P_1,\ldots,P_s$ of lengths $h_1,\ldots,h_s$. Then
$$\wt_P(S)=\sum_{j=1}^s\wt_{P_j}(S\cap P_j),$$
and $u=\max\{h_1,\ldots,h_s\}$. Then the multigraph is a weighted Cartesian product of the
individual chain multigraphs, with every edge multiplicity from the $j$-th chain multiplied by $q^{u-h_j}$. In particular, adjacent vertices differ only in coordinates
belonging to a single chain.
The generating function of the eigenvalue multiplicities is
\[
 \sum_{k=0}^n\mu_k z^k
 =\prod_{j=1}^s \Biggl(1+\sum_{a=1}^{h_j}
      (q-1)q^{a-1}z^a \Biggr).
\]
\end{example}

\begin{example}[diamond-poset]
Take $P$ with relations $1 \preP 2 \preP 4$ and $1 \preP 3 \preP 4$, where $2$ and $3$
are incomparable. Its principal filters are
$U_1=\{1,2,3,4\}$, $U_2=\{2,4\}$, $U_3=\{3,4\}$,
$U_4=\{4\}$. Hence $u=4$, $d=4q^4-q^3-2q^2-1$ and $\theta_k=d-kq^4$, $k=0,1,2,3,4$.
\end{example}

\subsection{Mixed-level case}
The above discussion can also be extended to alphabets of distinct positive integer sizes.
For integers $q_1,\ldots,q_n\ge2$ and $t\in \{0,\ldots,n\}$, a \emph{mixed-level POA} with parameters $\operatorname{POA}(M,P,(q_j),t)$ is a multiset~$C$ of words in $\prod_{j=1}^n\ZZ_{q_j}$ such that $|C|=M$ and each tuple on
every downset~$D$ with $|D|\le t$ occurs exactly $|C|/\prod_{j\in D}q_j$ times. Let $Q=\operatorname{lcm}(Q_1,\ldots,Q_n)$, where $Q_i=\prod_{j\in U_i}q_j,$ with $i=1,\ldots,n.$
For each nonzero $\textbf{z}\in \prod_{j=1}^n\ZZ_{q_j}$, define
\[
m_P(\textbf{z})=
\sum_{\substack{i\in[n]\\
                \operatorname{supp}(\textbf{z})\subseteq U_i}}
{Q}/{Q_i}.
\]

Let $\Gamma(P,(q_j))$ be the loopless multigraph on $\prod_{j=1}^n\ZZ_{q_j}$ in which distinct vertices $\textbf{x}$ and $\textbf{y}$ are joined by
$m_P(\textbf{y}-\textbf{x})$ edges. In particular, when $q_1=\cdots=q_n=q$, we have $Q_i=q^{u_i}$ and $Q=q^u$,
so this agrees with the preceding construction. When $P$ is an antichain, $\Gamma(P,(q_j))$ is the mixed-level Hamming multigraph of \cite[Definition~3]{KOP25}, and the following corollary reduces to \cite[Lemma~6 and Theorem~7]{KOP25}.

\begin{corollary}\label{cor:mixed}
The multigraph $\Gamma(P,(q_j))$ is connected and regular
of degree
\[
d=\sum_{i=1}^n\left(Q-\frac{Q}{Q_i}\right).
\]
Its eigenvalues are $\theta_k=d-Q k\ (k=0,\ldots,n),$
with corresponding multiplicities
\[
\mu_k=
\sum_{D\in\mathcal D_k(P)}
\Biggl(\,\prod_{j\in\max(D)}
\!\!\!
(q_j-1)\Biggr)
\Biggl(\,\prod_{j\in D\setminus\max(D)}
\!\!\!
q_j \Biggr).
\]
Moreover, for every $1\le t\le n$, a multiset $C$ is a $\operatorname{POA}(\OAsize,P,(q_j),t)$
if and only if it is an algebraic $t$-design in
$\Gamma(P,(q_j))$.
\end{corollary}

\begin{proof}
The characters~\eqref{eq:character} of Section~\ref{sec:2} are replaced by the characters
\[
\chi_\textbf{a}(\textbf{x})=\prod_{j=1}^n\xi_j^{\,a_jx_j},\ \ \  \textbf{a}\in \prod_{j=1}^n\ZZ_{q_j},
\]
of the group $\prod_{j=1}^n\ZZ_{q_j}$, where $\xi_j$ is a primitive $q_j$-th root of unity, as in \cite[Lemma~6]{KOP25}. They form an orthogonal basis of $\CC^{\prod_{j=1}^n\ZZ_{q_j}}$, the character $\chi_\textbf{a}$ depends only on the coordinates in $\supp(\textbf{a})$, and $\sum_{x\in\ZZ_{q_j}}\xi_j^{\,a_jx}$ equals $q_j$ if $a_j=0$ and $0$ otherwise. Hence, the proof of Lemma~\ref{lem:uniform} shows that $C$ is a $\operatorname{POA}(\OAsize,P,(q_j),t)$ if and only if $f_C\perp\cH_1\oplus\cdots\oplus\cH_t$, where now $\cH_k$ is spanned by the characters $\chi_\textbf{a}$ with $\wt_P(\supp(\textbf{a}))=k$.

In the proof of Theorem~\ref{thm:main}, exactly $Q_i-1$ nonzero words have support in $U_i$, which gives the stated degree $d$, and $m_P(\textbf{e}_j)\ge Q/Q_j>0$ gives connectivity.
The sum of $\chi_\textbf{a}(\textbf{z})$ over the words $\textbf{z}$ with $\supp(\textbf{z})\subseteq U_i$ equals $Q_i$ if $U_i\cap\supp(\textbf{a})=\varnothing$ and $0$ otherwise. Hence,
\[
T\chi_\textbf{a}=\Bigl(Q\cdot\bigl|\{i\in[n]:U_i\cap\supp(\textbf{a})=\varnothing\}\bigr|-\sum_{i=1}^n\frac{Q}{Q_i}\Bigr)\chi_\textbf{a}
=\bigl(d-Q\wP(\textbf{a})\bigr)\chi_\textbf{a},
\]
and $T$ acts on $\cH_k$ as multiplication by $\theta_k=d-Q k$.
Each $\cH_k$ is nonzero, as in the proof of Theorem~\ref{thm:main}. Thus, the eigenvalues are $\theta_0>\cdots>\theta_n$, the eigenspace of $\theta_k$ is $\cH_k$, and the equivalence with algebraic $t$-designs follows.

For the multiplicities, $\mu_k=\dim\cH_k$ is the number of words $\textbf{a}\in \prod_{j=1}^n\ZZ_{q_j}$ with $\wt_P(\supp(\textbf{a}))=k$, and exactly $\prod_{j\in S}(q_j-1)$ words have support $S$. Group these words
according to the downset $D=\langle\supp(\textbf{a})\rangle_P$, as in the proof of Proposition~\ref{prop:multiplicities}.
For each fixed downset $D$, this gives
\[
\sum_{S:\,\max(D)\subseteq S\subseteq D}\
\prod_{j\in S}(q_j-1)
=
 \Biggl(\,\prod_{j\in\max(D)}(q_j-1) \Biggr)
\Biggl(\,\prod_{j\in D\setminus\max(D)}q_j \Biggr).
\]
Summing over $D\in\mathcal D_k(P)$ yields the stated
formula for $\mu_k$.
\end{proof}

\section{Rao-type bounds and poset-metric anticodes}\label{sec:4}

The generalized Rao inequalities for classical ordered orthogonal arrays were established in~\cite{MS99a}, extending an earlier result for digital nets~\cite{SW97}.
We formulate analogous bounds for arbitrary posets using anticodes in the poset metric. The proof uses character
orthogonality and a dimension argument, following the general perspective on codes and designs described in~\cite{B95,MT09}.
For the Hamming metric, maximum anticodes were determined in~\cite{AK98}.

For any $\textbf{x},\textbf{y}\in \ZZ_q^n$, let $d_P(\textbf{x},\textbf{y})=\wP(\textbf{x}-\textbf{y})$, where $\wP(\textbf{x})=\wt_P(\supp(\textbf{x}))$ is the poset weight of $\textbf{x}$ defined in Section~\ref{sec:2}.
This is the translation-invariant poset metric of \cite{BGL95}.
Since $\supp(\textbf{x}+\textbf{y})\subseteq\supp(\textbf{x})\cup\supp(\textbf{y})$ and $\langle S\cup S'\rangle_P=\langle S\rangle_P\cup\langle S'\rangle_P$, for any $\textbf{x},\textbf{y}\in \ZZ_q^n$, we have
\begin{equation}\label{eq:weight-subadditive}
\wP(\textbf{x}\pm\textbf{y})\le\bigl|\langle\supp(\textbf{x})\rangle_P\cup\langle\supp(\textbf{y})\rangle_P\bigr|\le \wP(\textbf{x})+\wP(\textbf{y}).
\end{equation}
A set $\mathcal A\subseteq \ZZ_q^n$
is called an \emph{anticode of diameter at most $t$} if $d_P(\textbf{x},\textbf{y})\le t$ for all $\textbf{x},\textbf{y}\in\mathcal A$. Define
\[
\alpha_P(q,t)
=
\max\bigl\{
|\mathcal A|:
\mathcal A\subseteq \ZZ_q^n,\
d_P(\textbf{x},\textbf{y})\le t
\text{ for all }\textbf{x},\textbf{y}\in\mathcal A
\bigr\}.
\]

An anticode of diameter at most $t$ indexes a family of characters whose restrictions to the rows of a poset orthogonal array of strength $t$ are pairwise orthogonal.
This observation yields the following lower bound on the number of rows.

\begin{theorem}\label{thm:anticode}
Let $t\in \{1,\ldots,n\}$. If $C$ is a nonempty $\POA(\MM,P,q,t)$, then
\begin{equation}
\label{eq:poset-anticode-bound}
\MM\ge\alpha_P(q,t).
\end{equation}
\end{theorem}
\begin{proof}
Let $\chi_\textbf{a}$, $\textbf{a}\in \ZZ_q^n$, be the characters~\eqref{eq:character}, and
let $\mathcal A$ be any anticode of diameter at most $t$.
Regard the $\MM$ rows of $C$ as a sequence, repeating
words according to their multiplicities, and form the $\MM\times |\mathcal A|$ complex matrix whose column indexed by $\textbf{a}\in\mathcal A$ is
$\bigl(\chi_\textbf{a}(\textbf{x})\bigr)_{\textbf{x}\in C}$.
Fix distinct $\textbf{a},\textbf{b}\in\mathcal A$ and put $\textbf{c}=\textbf{a}-\textbf{b}\ne\textbf{0}$. Then $D=\langle\supp(\textbf{c})\rangle_P$ is a downset with $|D|=d_P(\textbf{a},\textbf{b})\le t$, and $\chi_\textbf{c}(\textbf{x})$ depends only on $\textbf{x}|_D$.
Since $C$ is uniform on $D$, every $\textbf{y}\in \ZZ_q^D$ occurs $\MM/q^{|D|}$ times as a restriction of a row, so
\[
  \sum_{\textbf{x}\in C}\chi_\textbf{a}(\textbf{x})\overline{\chi_\textbf{b}(\textbf{x})}
     =\sum_{\textbf{x}\in C}\chi_{\textbf{c}}(\textbf{x})
     =\frac{\MM}{q^{|D|}}\sum_{\textbf{y}\in \ZZ_q^D}\omega^{\sum_{j\in D}c_jy_j}=0,
\]
where the last sum vanishes by~\eqref{eq:character-sum} because $\textbf{c}|_D\ne\textbf{0}$.
All columns have squared norm $\MM$, since $|\chi_\textbf{a}(\textbf{x})|=1$. Hence, the columns are nonzero and pairwise orthogonal vectors in $\mathbb C^\MM$, whence $|\mathcal A|\le \MM$.
\end{proof}

If $D$ is any downset of size $t$, the subgroup of words supported
on $D$ has order $q^t$, and by~\eqref{eq:weight-subadditive} its diameter is at most $|D|=t$, because every difference of two such words is supported on $D$.  Hence,
\begin{equation}\label{eq:trivial-rao}
  \alpha_P(q,t)\ge q^t.
\end{equation}
Thus, the maximum-anticode bound
always includes the elementary bound $\MM\ge q^t$, which also follows from the integrality of $\MM/q^t$, whereas
some of the explicit Rao-type estimates below need not. Applying Theorem~\ref{thm:anticode} to explicit
anticodes gives the following Rao-type bounds.
For even strength, we use a ball in the poset metric, and for odd strength, we enlarge this ball using a pairwise intersecting family of downsets.

\begin{theorem}\label{thm:poset-rao}
Let $C$ be a nonempty multiset of $\ZZ_q^n$. Then the following hold:
\begin{enumerate}
\item[\textup{(i)}] If $C$ is a $\operatorname{POA}(\MM,P,q,2e)$, where $e$ is an integer with $1\le e\le\lfloor n/2\rfloor$, then
\begin{equation}
\label{eq:rao-even}
\MM\ge
\sum_{k=0}^e\mu_k
=
\sum_{D\in\mathcal D_{\le e}(P)}
(q-1)^{|\max(D)|}q^{|D|-|\max(D)|}.
\end{equation}

\item[\textup{(ii)}] If $C$ is a $\operatorname{POA}(\MM,P,q,2e+1)$, where $e$ is a nonnegative integer with $2e+1\le n$, and
$\mathcal F\subseteq\mathcal D_{e+1}(P)$ satisfies $D\cap E\ne\varnothing$ for all distinct $D,E\in\mathcal F$, then
\begin{equation}
\label{eq:rao-odd}
\MM\ge
\sum_{k=0}^e\mu_k
+
\sum_{D\in\mathcal F}
(q-1)^{|\max(D)|}q^{e+1-|\max(D)|}.
\end{equation}
\end{enumerate}
\end{theorem}

\begin{proof}
For \textup{(i)}, take $\mathcal A_e=\{\textbf{a}\in \ZZ_q^n:\wP(\textbf{a})\le e\}$.
For $\textbf{a},\textbf{b}\in\mathcal A_e$, it follows from~\eqref{eq:weight-subadditive} that $d_P(\textbf{a},\textbf{b})=\wP(\textbf{a}-\textbf{b})\le \wP(\textbf{a})+\wP(\textbf{b})\le2e$, so $\mathcal A_e$ is an anticode of diameter at most~$2e$.
By~\eqref{eq:words-with-downset}, its size is $\sum_{k=0}^e\mu_k$, which equals the right-hand side of~\eqref{eq:rao-even} by Proposition~\ref{prop:multiplicities}. Theorem~\ref{thm:anticode} now proves~(i).

For \textup{(ii)}, consider
\[
\mathcal B
=
\mathcal A_e
\cup
\bigl\{
\textbf{a}\in \ZZ_q^n:
\langle\operatorname{supp}(\textbf{a})\rangle_P\in\mathcal F
\bigr\}.
\]
The two sets in this union are disjoint, since every added word has weight $e+1$.
By~\eqref{eq:weight-subadditive}, the distance between an added word and
any word in $\mathcal A_e$ is at most $(e+1)+e=2e+1$, and two words of $\mathcal A_e$ are at distance at most $2e$.
Let $\textbf{a},\textbf{b}$ be two added words with generated downsets $D,E\in\mathcal F$.
If $D=E$, then $d_P(\textbf{a},\textbf{b})\le|D|=e+1\le2e+1$. If $D\ne E$, then $D\cap E\ne\varnothing$ by assumption, and~\eqref{eq:weight-subadditive} gives
\[
d_P(\textbf{a},\textbf{b})\le|D\cup E|=|D|+|E|-|D\cap E|\le2e+1.
\]
Thus, $\mathcal B$ is an anticode of diameter at most $2e+1$. By~\eqref{eq:words-with-downset}, the cardinality of $\mathcal B$ is the right-hand side
of~\eqref{eq:rao-odd}. Applying Theorem~\ref{thm:anticode} completes the proof.
\end{proof}

The following examples attain the even- and odd-strength bounds in Theorem~\ref{thm:poset-rao}.
We use Corollary~\ref{cor:OA-code}
that relates the strength of a linear POA with the minimum poset weight of the dual code.

\begin{example}\label{ex:rao-even-dual}
Let $q=2$ and let $P$ be the poset on $[9]$ whose only strict relations are $1\preP8$ and $1\preP9$. Let $C$ be generated by the matrix
\[
K=
\begin{pmatrix}
1&0&0&1&1&0&1&0&0\\
0&1&0&1&0&1&1&1&0\\
0&0&1&0&1&1&1&0&1
\end{pmatrix}.
\]
In fact, $C$ is a $\POA(8,P,2,2)$ of exact strength two.
Indeed, the first seven columns of $K$ are the seven nonzero binary triples, and the only equal pairs of columns have indices $(2,8)$ and $(3,9)$. Each of these two pairs generates a downset of size three. Thus no nonzero word of $\ker K$ has $P$-weight less than three.
The poset $P$ has seven minimal elements, so $\mu_0=1$ and $\mu_1=7$.
Taking $e=1$ in~\eqref{eq:rao-even} gives
\[
|C|\ge\mu_0+\mu_1=8.
\]
Thus, equality holds.
Moreover, the radius-one balls in the $P$-metric centered at the
words of $C^\perp$ are disjoint, since the minimum $P$-weight of $C^\perp$
is three. Each ball has eight words, and $|C^\perp|\cdot8=64\cdot8=2^9$.
Therefore, $C^\perp$ is a $1$-perfect code in the $P$-metric.
\end{example}

In the example above, the poset ball of radius~$1$ is essentially the Hamming ball in the first seven coordinates, and one can easily observe that the construction is based on a $3\times 7$
check matrix of the Hamming code, a perfect code
in the $7$-dimensional binary Hamming space.
The next two examples are based on radius-$2$ balls that are not redused to balls in Hamming spaces.
\begin{example}\label{ex:rao-even-dual-two}
Let $q=2$ and let $P$ be the union of the disjoint chains
$1\preP 2$, $3\preP4$, $5\preP6$, $7\preP8$, $9\preP10$, $11$.
Let $C$ has the generator matrix
\[
K=
\left(
\begin{array}{ccccccccccc}
1&0&0&0&0&0&1&0&0&1&1\\
0&1&0&0&1&0&1&1&0&1&0\\
0&0&1&0&1&0&0&0&0&1&1\\
0&0&0&1&1&0&0&1&1&1&0\\
0&0&0&0&0&1&1&1&1&1&1
\end{array}\right).
\]
The poset $P$ has six minimal elements and five
elements generating downsets of size two. Hence,
$
\mu_0 + \mu_1+\mu_2 =1+ 6 +\binom62{+}2{\cdot}5=1+6+25=32
$.
A direct calculation shows that the $32$ vectors
of $P$-weight at most two have pairwise distinct
syndromes with respect to $K$.
Since every vector of $P$-weight at most four
can be represented as the sum of two vectors
of $P$-weight at most two (this is not true for an arbitrary poset), the minimum
$P$-distance of $C^\perp$ is at least five.
Consequently, $C$ is a $\POA(32,P,2,4)$.
Since
$
|C|=\mu_0+\mu_1+\mu_2
$,
the array $C$ is tight with respect to~\eqref{eq:rao-even}, $e=2$.
Moreover, $C^\perp$ is a distance-$5$ perfect code in the $P$-metric.
\end{example}

In the next example, the poset is not the union of disjoint chains.

\begin{example}\label{ex:rao-even-nonchains}
Let $P=(S,\leP)$ be defined by
$1 \preP \{14,28,38,43,52,63,100,111,119,123\}$,
$2 \preP \{71,75,83,88,112,125\}$,
$4 \preP \{51,56,82,89,104,113\}$,
$8 \preP \{22,50,57,95,124\}$,
$16 \preP \{23,76,105\}$,
$32 \preP \{70,74,126\}$,
$64 \preP \{21\}$,
$27 \preP \{84\}$,
$99 \preP \{77\}$,
$45 \preP \emptyset$;
i.e., $P$ has $10$ minimal elements.
The size of $S$ is $46$, but $S$ is not $[46]$: for convenience,
we have chosen the numbers
whose $7$-digit binary representations are the columns of a $7\times 46$ matrix generating the required orthogonal array~$C$ with parameters $\POA(128,P,2,4)$. The size of a radius-$2$ ball in the $P$-metric
is $\mu_0+\mu_1+\mu_2=1+10+\binom{10}{2}{+}2{\cdot}36=1+10+117=2^7$.
It is not difficult to check that the $128$ syndromes of all words of $P$-weight at most~$2$
are distinct; so, the radius-$2$ balls centered in the codewords of~$C^\perp$ are disjoint and partition the space.
However, this is not enough to ensure that the minimum distance of~$C^\perp$ is at least~$5$ (equivalently, $C$ has strength at least~$4$): there are words of $P$-weight less than~$5$ (for example, with support $\{1,14,28\}$) that cannot be represented as the sum of two words of $P$-weight at most~$2$.
It is sufficient to check that each zero-sum (in the binary sense)
triple or quadruple of elements of~$P$ induce a downset of size at least~$5$.
\end{example}

\begin{example}\label{ex:rao-odd-dual}
Let $q=2$ and let $P$ be the poset on $[8]$ whose only strict relations are $1\preP2$ and $1\preP3$. Let
\[
K=
\begin{pmatrix}
1&1&1&1&1&1&1&1\\
0&1&0&1&0&1&0&1\\
0&0&1&1&0&0&1&1\\
0&0&0&0&1&1&1&1
\end{pmatrix}.
\]
Actually, $C$ is a $\POA(16,P,2,3)$ of exact strength three.
Indeed, the columns of $K$ are the eight distinct vectors $(1,v)^\top$ with $v\in\mathbb F_2^3$. Because of the first row, every word of $\ker K$ has even weight, and this weight is not two since the columns are distinct. The first four columns sum to zero, and their positions form a downset of size four. Hence the minimum nonzero $P$-weight of $\ker K$ is four.
Here $\mu_0=1$ and $\mu_1=6$.
For $e=1$, take
\[
\mathcal F=\bigl\{\{1,j\}:2\le j\le8\bigr\}.
\]
All members of $\mathcal F$ are downsets and contain $1$, so they
pairwise intersect.
The sets $\{1,2\}$ and $\{1,3\}$ each have one maximal element,
whereas the other five members have two maximal elements.
Therefore, \eqref{eq:rao-odd} gives
\[
|C|\ge\mu_0+\mu_1+
\sum_{I\in\mathcal F}2^{2-|\max(I)|}
=1+6+2+2+5=16.
\]
Thus, equality holds in the odd-strength bound.
\end{example}

For a given poset, the second term in~\eqref{eq:rao-odd} can be maximized over all admissible
families $\mathcal F$.
For a disjoint union of equal-length chains, the bounds in Theorem~\ref{thm:poset-rao} can be expressed using
generating functions.
For a polynomial $F(z)$, write $[z^k]F(z)$ for the coefficient of $z^k$.

\begin{corollary}\label{cor:martin-stinson}
Suppose that $P$ consists of the disjoint union of $s$ chains, each of length $\ell$ with $n=s\ell$. Let
\[
\AAA(z)=1+\sum_{j=1}^{\ell}(q-1)q^{j-1}z^j.
\]
\begin{enumerate}
\item[\textup{(i)}] For every integer $e$ with $1\le e\le\lfloor n/2\rfloor$, a nonempty $\operatorname{OOA}(\MM,P,q,2e)$ satisfies
\begin{equation}\label{eq:classical-rao-even}
       \MM\ge\sum_{k=0}^{e}[z^k]\AAA(z)^s.
\end{equation}
\item[\textup{(ii)}] For every integer $e$ with $1\le 2e+1\le n$, a nonempty $\operatorname{OOA}(\MM,P,q,2e+1)$ satisfies
\begin{equation}\label{eq:classical-rao-odd}
  \MM\ge \sum_{k=0}^{e}[z^k]\AAA(z)^s
            +[z^{e+1}](\AAA(z)-1)\AAA(z)^{s-1}.
\end{equation}
\end{enumerate}
In fact, these are the generalized Rao bounds in \cite[Theorem~3.5]{MS99a}.
\end{corollary}
\begin{proof}
By Example~\ref{ex:unequal-length} with $h_1=\cdots=h_s=\ell$, we have $\mu_k=[z^k]\AAA(z)^s$. Hence, \eqref{eq:classical-rao-even} follows from \eqref{eq:rao-even}.

For odd strength, apply \eqref{eq:rao-odd} with $\mathcal F$ consisting of all downsets of size $e+1$ that contain the minimal element of the first chain.
These downsets pairwise intersect, so $\mathcal F$ is admissible.
A downset $D=D_1\cup\cdots\cup D_s$, with $D_j$ an initial segment of the $j$-th chain, belongs to $\mathcal F$ if and only if $|D|=e+1$ and $D_1\ne\varnothing$.
As in Example~\ref{ex:unequal-length}, the weight $(q-1)^{|\max(D)|}q^{e+1-|\max(D)|}$ factorizes over the chains, and the condition $D_1\ne\varnothing$ replaces the factor $\AAA(z)$ of the first chain by $\AAA(z)-1$.
The total contribution of $\mathcal F$ is therefore $[z^{e+1}]\bigl((\AAA(z)-1)\AAA(z)^{s-1}\bigr)$.
\end{proof}

\begin{remark}\label{rem:rao-context}
The anticode bound is an instance of the general dimension
method underlying Fisher-type inequalities for designs;
see, e.g., Martin and Tanaka~\cite[Section~5]{MT09}.
In our setting, the method takes a particularly simple form: characters indexed by a poset-metric anticode
are mutually orthogonal when restricted to a POA, since their pairwise products with conjugation
correspond to differences of their indices.
Thus, we do not claim novelty for the abstract method, but apply it to arbitrary posets.

For a single chain, we have $\alpha_P(q,t)=q^t$, because two words at distance at most $t$ must agree
in every coordinate beyond the $t$-th, while \eqref{eq:rao-even} with $t=2e$ gives only
$\sum_{k=0}^e\mu_k=q^e$ by Example~\ref{ex:chain}.
Thus, the maximum-anticode bound can be substantially stronger than the explicit sum~\eqref{eq:rao-even},
even in the ordered setting.
Note that \eqref{eq:poset-anticode-bound} is a lower bound for arrays, rather than the usual code--anticode upper bound for distance-separated codes.
\end{remark}

\section{The Bierbrauer--Friedman bound for poset orthogonal arrays}\label{sec:5}

We first establish the poset BF bound and characterize equality in terms of completely regular
codes, see the definition below. We then give a subspace-partition criterion for additive arrays attaining the bound and present explicit constructions.

 A nonempty proper vertex subset~$C$ of the vertex set of a regular multigraph is called a \emph{completely regular code} of \emph{covering radius}~$1$ with \emph{intersection array} $\{b;c\}$ (briefly, $\{b;c\}$-CR or CR-$1$) if every vertex
of~$C$ has exactly $b$ neighbors outside $C$, and every vertex outside~$C$ has exactly~$c$ neighbors in~$C$, counted with multiplicity of the corresponding edges.
\begin{remark}
 There are plenty of concepts that are equivalent to CR-$1$ codes,
 at least for regular graphs, with some differences in notations
 and treatments for irregular graphs:
 equitable $2$-partitions, perfect $2$-colorings, $2$-class partition designs, intriguing sets, regular sets, \ldots .
 We prefer the terminology of completely regular codes because
 the connection we establish belongs to the family of results
 (see, e.g., \cite[Section~1.4]{KP:Ch1})
 that connect optimal structures to completely regular codes, not necessarily of covering radius one.
 In particular, some optimal binary orthogonal arrays can be treated as CR-$2$ (general CR-$\rho$ are not defined here).
\end{remark}

\subsection{The Bierbrauer--Friedman bound}\label{sec:5.1}

\begin{lemma}[{\cite[Theorem~1.6(d)]{KP:Ch1}}]\label{lem:basic-bound}
The cardinality of an algebraic $t$-design $C$ in a $d$-regular multigraph $G=(V,E)$ with eigenvalues $d=\theta_0>\theta_1>\ldots>\theta_D$, $1<t<D$,
satisfies the inequality
\begin{eqnarray}\label{bound-1}
\frac{|C|}{|V|} &\geq& \frac{-\theta_{t+1}}{d-\theta_{t+1}}.
\end{eqnarray}
Moreover, a multiset $C$ of vertices of $G$ is an algebraic $t$-design meeting ${\rm(\ref{bound-1})}$ with equality if and only if $C$ is simple and a $\{d;-\theta_{t+1}\}$-CR code.
\end{lemma}

\begin{theorem}\label{thm:BF}
Let $1 \leq t<n$ and let $C$ be a nonempty $\POA(\OAsize,P,q,t)$.
Then
\begin{equation}\label{eq:BF}
 \frac{|C|}{q^n}\ge
 1-\frac{d}{q^u(t+1)}
 =1-\frac{\displaystyle\sum_{i=1}^n(1-q^{-u_i})}{t+1}.
\end{equation}
If $\nu=q^u(t+1)-d>0$, then equality holds if and only if
$C$ has no repeated rows and is a
$\{d;\nu\}$-CR code in $\Gamma(P,q)$.
In this case, $C$ is independent
and
\begin{equation}
\label{eq:poset-bf-equality-space}
f_C=\mathbf1_C\in\mathcal H_0\oplus\mathcal H_{t+1}.
\end{equation}
\end{theorem}
Readily, bound \eqref{eq:BF} is nontrivial only if
$t+1  > \displaystyle \sum_{i=1}^n(1-q^{-u_i})$.
\begin{proof}
By Theorem~\ref{thm:main}, $C$ is an algebraic $t$-design in the
$d$-regular multigraph $\Gamma(P,q)$ on $q^n$ vertices, with
$\theta_{t+1}=d-q^u(t+1)$. Thus, Lemma~\ref{lem:basic-bound} gives
\[
\frac{|C|}{q^n}
\ge \frac{-\theta_{t+1}}{d-\theta_{t+1}}
=1-\frac{d}{q^u(t+1)}
=1-\frac{\sum_{i=1}^{n}(1-q^{-u_i})}{t+1}.
\]
If the equality holds, $C$ is simple and independent. It also gives $T f_C=\nu(\mathbf 1_{\ZZ_q^n}-f_C)$, so
\[
(T+\nu I)\left(f_C-\frac{\nu}{d+\nu}\mathbf 1_{\ZZ_q^n}\right)=0.
\]
Since $-\nu=\theta_{t+1}$, Theorem~\ref{thm:main} identifies the kernel of $T+\nu I$ with $\mathcal H_{t+1}$.
This proves~\eqref{eq:poset-bf-equality-space}.
\end{proof}

\begin{corollary}\label{cor:bf-chains}
Suppose that $P$ is the disjoint union of $s$ chains of respective lengths $\ell_1,\ldots,\ell_s$, with $n=\sum_{i=1}^s\ell_i$ and let
$ u =\max\{\ell_1,\ldots,\ell_s\}$. Then, every nonempty $\POA(\OAsize,P,q,t)$ with $0 < t<n$
satisfies
\begin{equation}\label{eq:bf-chains}
 |C|\ge\frac{q^n}{t+1}
 \biggl(t+1-n+\frac1{q-1}\sum_{i=1}^s\big(1-q^{-\ell_i}\big)\biggr).
\end{equation}
The associated multigraph has
\begin{equation*}
 d=nq^ u -\sum_{i=1}^s q^{ u -\ell_i}[\ell_i]_q.
\end{equation*}
For equal lengths $\ell_i= u $, inequality~\eqref{eq:bf-chains}
becomes
\begin{equation}\label{eq:dual-plotkin}
 |C|\ge q^{s u } \Biggl(1-\frac{s}{t+1}
 \biggl( u - \frac{1-q^{-u}}{q-1} \biggr)\Biggr), 
\end{equation}
which is the dual Plotkin bound obtained in \cite[Theorem 5]{MV07}.
\end{corollary}
\begin{proof}
For a chain of length $\ell_i$, the principal-filter sizes run
through $1,\ldots,\ell_i$. Therefore
\[
 \sum_{i=1}^n\bigl(1-q^{-u_i}\bigr)
 =n-\sum_{j=1}^s\sum_{a=1}^{\ell_j}q^{-a}
 =n-\frac1{q-1}\sum_{j=1}^s(1-q^{-\ell_j}).
\]
Substitute this into~\eqref{eq:BF} proving the desired result.
\end{proof}

Finally,
a similar argument to that in Theorem~\ref{thm:BF} yields the following bound for mixed-level POAs, and we omit the proof here.

\begin{corollary}
\label{amend:cor:mixed-bf}
Let $C$ be a nonempty mixed-level
$\operatorname{POA}(\MM,P,(q_j),t)$, where $1\le t<n$. Let $N=\prod_{j=1}^n q_j,\ Q_i=\prod_{j\in U_i}q_j$ and $Q=\operatorname{lcm}(Q_1,\ldots,Q_n).$
Then we have
\[
 \MM\ge N\Bigg(\,\,1-
       \frac{\displaystyle\sum_{i=1}^n(1-Q_i^{-1})}{t+1}\,\,\Bigg).
\]
If the right-hand side is positive, equality holds if and only if $C$
is simple and a $\{d;\nu\}$-CR code in the multigraph $\Gamma(P,(q_j))$, where $\displaystyle d= Q \sum_{i=1}^n(1-Q_i^{-1})$ and $\nu= Q (t+1)-d.$
\end{corollary}

\subsection{Arrays attaining the Bierbrauer--Friedman bound}\label{sec:5.2}

For additive arrays, the equality condition has equivalent descriptions in terms of dual words and subspace partitions.
We first prove these descriptions, and then use them to construct arrays attaining the BF bound.

Let $q=p^a$, where $p$ is prime and $a\ge1$. In this subsection, we use the alphabet $\mathbb F_p^a$ instead of $\ZZ_q$, and consider words in $(\mathbb F_p^a)^n$.
For $\textbf{x}\in (\mathbb F_p^a)^n$, let $\widehat {\textbf{x}}\in\mathbb F_p^{an}$
be the vector obtained by concatenating its $n$ symbols.
By Remark~\ref{rem:field}, any bijection between $\ZZ_q$ and $\mathbb F_p^a$, applied in every coordinate, preserves the array conditions and the multigraph $\Gamma(P,q)$, so all results of the previous sections remain valid for this alphabet.
In particular, $\Gamma(P,q)$ may be viewed as the Cayley multigraph on the group $(\mathbb F_p^a)^n$ with $T_{\textbf{x},\textbf{y}}=m_P(\textbf{y}-\textbf{x})$.
We call $C$ additive if its expanded words form an $\mathbb F_p$-linear subspace of $\mathbb F_p^{an}$. Such a code need not be $\mathbb F_q$-linear.
All uses of additivity below refer to this vector-space structure, which for $a>1$ differs from addition in $\mathbb Z_{p^a}$.

Let $H$ be an $m\times an$ matrix of rank $m\ge1$ over $\mathbb F_p$, with its columns grouped into $n$ coordinate blocks of width $a$.
Let
\[
 C=\{\textbf{x}\in (\mathbb F_p^a)^n:H\widehat{\textbf{x}}^\top=0\},
\]
and we have $|C|=q^np^{-m}$. The expanded dual code is the row space of $H$ over $\mathbb F_p$, and we identify it with $C^\perp\subseteq (\mathbb F_p^a)^n$ through the same
coordinate blocks. Note that $u=\max_{i\in[n]}u_i$, and $d$ denotes the degree of $\Gamma(P,q)$ from Section~\ref{sec:3}.
For each $i\in[n]$, define
\begin{equation}\label{eq:filter-spaces}
V_i=\operatorname{colsp}_{\mathbb F_p}(H|_{U_i})
\le\mathbb F_p^m \ \ {\rm and} \ \ c_i=q^{u-u_i}.
\end{equation}
Here $H|_{U_i}$ contains all coordinate blocks indexed by $U_i$.
Thus, $V_i=\{H\widehat{\textbf{x}}^\top:\textbf{x}\in (\mathbb F_p^a)^n,\ \supp(\textbf{x})\subseteq U_i\}$ is the set of syndromes produced by words supported on $U_i$, and $\dim_{\mathbb F_p}V_i\le au_i$.
The integer $c_i$ is the weight attached to $U_i$ in the graph construction~\eqref{eq:edge-multiplicity}.
All complements $V_i^\perp$ are taken in $\mathbb F_p^m$ with respect to its standard dot product.

For a nonnegative integer $\lambda$, an indexed multiset of subspaces
is called a \emph{$\lambda$-fold partition} of $\mathbb F_p^m$ if every
nonzero vector belongs to exactly $\lambda$ members, counted with
repetitions. Zero subspaces are allowed and cover no nonzero vectors.
The notation $c\times V$ means that $V$ occurs $c$ times.
The next theorem is the poset analogue of the characterization of additive mixed-level OAs attaining the BF bound in terms of multispreads \cite[Theorem~14]{KOP25}.

\begin{theorem}\label{thm:additive-equality}
Keep the notation above. Denote
\begin{equation}
\label{eq:equality-parameters}
 \nu=\frac{d}{p^m-1},\ \
 w_*=\frac{d+\nu}{q^u}
     =\frac{dp^m}{q^u(p^m-1)},\ \
 \rho=n-w_*.
\end{equation}
Assume that $w_*$ is an integer with $2\le w_*\le n$. Then $\nu$ is a positive integer, and the following
assertions are equivalent:
\begin{enumerate}
\item[\rm(i)] $C$ is a $\operatorname{POA}(|C|,P,q,t)$ attaining the bound in Theorem \ref{thm:BF} with $t=w_*-1$.
\item[\rm(ii)] $C$ is a $\{d;\nu\}$-CR code in $\Gamma(P,q)$.
\item[\rm(iii)] Every nonzero word of $C^\perp$ has $P$-weight $w_*$.
\item[\rm(iv)] The multiset $\{c_i\times V_i:i\in P\}$ is a $\nu$-fold partition of $\mathbb F_p^m$.
\item[\rm(v)] The unweighted indexed multiset
$\{V_i^\perp:i\in P\}$ is a $\rho$-fold partition of
$\mathbb F_p^m$.
\end{enumerate}
When these conditions hold, $C$ has exact strength $w_*-1$, and
\begin{equation}
\label{eq:filter-ranks}
\operatorname{rank}_{\mathbb F_p}(H|_{U_i})
=\dim_{\mathbb F_p}V_i
=au_i,
\end{equation}
where $i\in[n]$. Hence, the projection of $C^\perp$ onto $U_i$ is all of $(\mathbb F_p^a)^{U_i}$.
\end{theorem}

\begin{proof}
The integer $w_*$ satisfies $q^u(p^m-1)w_*=dp^m$.
Since $\gcd(p^m,p^m-1)=1$, we have $(p^m-1)\mid d$. As $d>0$, it follows that $\nu$ is a positive integer.
Thus, the parameters satisfy $q^u w_*=d+\nu=p^m\nu$ and $\sum_{i=1}^n c_i=q^u n-d=q^u(n-w_*)+(q^u w_*-d)=q^u\rho+\nu$.

\textup{(i)}$\Longleftrightarrow$\textup{(ii)}.
Let $t=w_*-1$. Then $\theta_{t+1}=d-q^u w_*=-\nu<0$, $q^u(t+1)-d=\nu$, and
\[
\frac{|C|}{q^n}
=p^{-m}
=\frac{\nu}{d+\nu}
=\frac{-\theta_{t+1}}{d-\theta_{t+1}}.
\]
The set $C$ has no repeated words, and the rest follows from Theorem~\ref{thm:BF}.

For $\textbf{b}\in\mathbb F_p^m$, define
$\chi_\textbf{b}(\textbf{x})=\exp(2\pi\mathrm{i}\,\textbf{b}H\widehat{\textbf{x}}^\top/p)$.
Since $H$ has rank $m$, these are $p^m$ distinct characters of the group $\mathbb F_p^{an}$. By character orthogonality and Theorem~\ref{thm:main} (see Remark~\ref{rem:field}),
\[
\mathbf1_C=p^{-m}\sum_{\textbf{b}\in\mathbb F_p^m}\chi_\textbf{b},\qquad
T\chi_\textbf{b}=\bigl(d-q^u \wP(\textbf{b}H)\bigr)\chi_\textbf{b},
\]
where $\textbf{b}H$ is read in its $n$ coordinate blocks. Now \textup{(ii)} is equivalent to $T\mathbf1_C=\nu(\mathbf1_{(\mathbb F_p^a)^n}-\mathbf1_C).$
The constant coefficients agree because $d+\nu=p^m\nu$. The other coefficients agree exactly when $d-q^u \wP(\textbf{b}H)=-\nu$ for every $\textbf{b}\ne\textbf{0}$.
This is \textup{(iii)}, since $q^u w_*=d+\nu$.

\textup{(iii)}$\Longleftrightarrow$\textup{(v)}.
For each $i$, we have $\textbf{b}\in V_i^\perp$ if and only if $\textbf{b}(H|_{U_i})=0.$ This means that $\textbf{b}H$ vanishes on $U_i$. The poset-weight identity \eqref{eq:union-identity} gives
\begin{equation}
\label{eq:weight-cover}
\wP(\textbf{b}H)=n-\sum_{i=1}^n\mathbf1_{V_i^\perp}(\textbf{b}),
\end{equation}
where $\textbf{b}\in \mathbb{F}_p^m$. Hence \textup{(iii)} holds exactly when each nonzero
$\textbf{b}$ belongs to $\rho=n-w_*$ of the indexed subspaces $V_i^\perp$.

\textup{(iv)}$\Longleftrightarrow$\textup{(v)}.
Write $v_i=\dim V_i\le a {u_i}$ and $Q=q^u$. We first show that each of the two conditions forces $v_i=a {u_i}$ for every $i$.
Suppose that \textup{(iv)} holds. Counting nonzero vectors
with multiplicities gives
\[
\sum_{i=1}^n c_i(p^{v_i}-1)
=\nu(p^m-1)
=d
=\sum_{i=1}^n c_i(p^{a {u_i}}-1).
\]
Suppose that \textup{(v)} holds. Counting nonzero vectors in the subspaces $V_i^\perp$ gives $\sum_{i=1}^n(p^{m-v_i}-1)=\rho(p^m-1)$, that is,
\[
\sum_{i=1}^n p^{-v_i}
=\rho+\frac{n-\rho}{p^m}
=n-\frac{d}{Q}
=\sum_{i=1}^n q^{-{u_i}}.
\]
In both cases, since $v_i\le a {u_i}$, equality forces $v_i=a {u_i}$, and hence $c_ip^{v_i}=Q$, for every $i$.

Define $F(\textbf{y})=\sum_{i=1}^n c_i\mathbf1_{V_i}(\textbf{y})$ for $\textbf{y}\in\mathbb F_p^m$, and let
$\widehat F(\textbf{b})=\sum_{\textbf{y}\in\mathbb F_p^m}F(\textbf{y})\exp(2\pi\mathrm{i}\,\textbf{b}\textbf{y}^\top/p)$ for $\textbf{b}\in\mathbb F_p^m$.
By character orthogonality,
\[
\widehat F(\textbf{b})
=\sum_{i=1}^n c_ip^{v_i}\mathbf1_{V_i^\perp}(\textbf{b})
=Q\sum_{i=1}^n\mathbf1_{V_i^\perp}(\textbf{b}).
\]
If \textup{(iv)} holds, then $F(\textbf{y})=\nu$ for $\textbf{y}\ne\textbf{0}$, so for $\textbf{b}\ne\textbf{0}$ we get
$\widehat F(\textbf{b})=F(\textbf{0})-\nu=\sum_{i=1}^n c_i-\nu=Q\rho$. Thus \textup{(v)} holds.
Conversely, if \textup{(v)} holds, then $\widehat F(\textbf{0})=Q n$ and $\widehat F(\textbf{b})=Q\rho$ for $\textbf{b}\ne\textbf{0}$. Fourier inversion gives, for every $\textbf{y}\ne\textbf{0}$,
\[
F(\textbf{y})=\frac{Q}{p^m}(n-\rho)=\frac{Q w_*}{p^m}=\nu,
\]
which is \textup{(iv)}.

Finally, the character expansion gives $\mathbf1_C\in\mathcal H_0\oplus\mathcal H_{w_*}.$
Its $\mathcal H_{w_*}$-component is nonzero.
This follows from $m\ge1$ and the distinct characters.
Lemma~\ref{lem:uniform} gives exact strength $w_*-1$.
The rank equality was proved above.
It makes the row space of $H|_{U_i}$ equal to
$\mathbb F_p^{au_i}$.
This row space is the projection of the expanded dual
code onto $U_i$. The surjectivity statement follows.
\end{proof}

\begin{remark}\label{rem:fq-linear}
Suppose $H\in\mathbb F_q^{k\times n}$ has rank $k\ge1$ and set $C=\ker H=\{\textbf{x}\in\mathbb F_q^n:H\textbf{x}^\top=\textbf{0}\}$.
Use one column for each coordinate.
Take the spaces $V_i$ and their orthogonal complements
over $\mathbb F_q$. Then $|C|=q^{n-k},$ and put
\[
\nu=\frac{d}{q^k-1},\ \ w_*=\frac{d+\nu}{q^u}, \ \ \rho=n-w_*.
\]
Under the corresponding assumptions on $w_*$,
all conclusions of Theorem~\ref{thm:additive-equality} hold.
In particular, $\operatorname{rank}_{\mathbb F_q}(H|_{U_i})=u_i$ with $i\in [n].$
To see this, expand the code over $\mathbb F_p$, and the expanded check matrix has rank $m=ak$.
For an $\mathbb F_q$-linear code, its trace annihilator is its ordinary $\mathbb F_q$-dual.
\end{remark}

\begin{example}
Let $P$ consist of three chains of lengths $(1,2,2)$. Consider the $2\times(1+2+2)$ matrix of the form
\[
H=\left(
\begin{array}{c|cc|cc}
0&0&1&0&1\\
1&1&0&1&1
\end{array}
\right)
\]
over $\mathbb F_2$. Its nullspace $C=\ker H$ is an additive $\operatorname{POA}(8,P,2,3)$ attaining the BF bound.
\begin{itemize}
\item
The matrix $H$ has rank two, so $|C|=2^{5-2}=8$. The principal filters are $U_1=\{1\}$, $U_2=\{2,3\}$, $U_3=\{3\}$, $U_4=\{4,5\}$, and $U_5=\{5\}$, so $u=2$.

\item
The graph $\Gamma(P,2)$ has degree $d=12$, and eigenvalue $\theta_{t+1}=\theta_4=-4$.
Hence
\[
\nu=\frac{d}{2^m-1}
=\frac{12}{2^2-1}=4=-\theta_4\ \ {\rm and}\ \ w_*=\frac{d+\nu}{q^u}=4.
\]

\item
Let
\[
L_\infty=\langle(0,1)\rangle,\qquad
L_0=\langle(1,0)\rangle,\qquad
L_1=\langle(1,1)\rangle,
\]
the column spaces corresponding to the five sets $U_i$ are
\[
(V_1,\ldots,V_5)
=(L_\infty,\mathbb F_2^2,L_0,\mathbb F_2^2,L_1),
\]
with weights $(c_1,\ldots,c_5)=(2,1,2,1,2)$.
Thus, the weighted multiset is
\[
\{2\times L_\infty,\mathbb F_2^2,
  2\times L_0,\mathbb F_2^2,2\times L_1\}.
\]
Each nonzero vector is covered twice by the whole-space
members and twice by its unique line. Hence this is a
$\nu$-fold partition with $\nu=4$.

\item
The unweighted multiset of orthogonal complements is
\[
\{V_i^\perp:1\le i\le5\}
=\{L_0,\{0\},L_\infty,\{0\},L_1\}.
\]
The three lines cover each nonzero vector exactly once.
Thus it is a $\rho$-fold partition with
$\rho=n-w_*=5-4=1$.
\end{itemize}
\end{example}

\begin{example}
Let $q=2$ and let $P$ be the poset whose only strict relations are $1 \preP 2$ and $1 \preP 3$. The other five elements are isolated,
so $P$ is not a disjoint union of chains. Define
\[
 H=\begin{pmatrix}
 1&0&0&1&1&1&0&1\\
 0&1&0&0&1&0&1&1\\
 0&0&1&0&0&1&1&1
 \end{pmatrix},\qquad C=\ker H.
\]
The first three columns are linearly independent, so $H$ has rank
three and $|C|=2^{8-3}=32$.
The principal filters are $U_1=\{1,2,3\}$ and $U_j=\{j\}$ for
$2\le j\le8$. Hence, $u=3$ and
\[
 d=8\left((1-2^{-3})+7(1-2^{-1})\right)=35.
\]
The weights are $c_1=1$ and $c_j=4$ for $2\le j\le8$.
The columns numbered $2,\ldots,8$ are exactly the seven nonzero
vectors of $\mathbb F_2^3$. Thus $V_1=\mathbb F_2^3$, and
$V_2,\ldots,V_8$ are its seven distinct one-dimensional subspaces.
The corresponding weighted multiset consists of the whole space
once and each line 4 times. It is therefore a 5-fold partition.
Since
\[
 \nu=\frac{35}{2^3-1}=5 \ \ {\rm and}\ \  w_*=\frac{35+5}{8}=5,
\]
Theorem~\ref{thm:additive-equality} shows that $C$ is a $\operatorname{POA}(32,P,2,4)$ of exact strength four and a
$\{35;5\}$-CR code. It attains the BF bound:
\[
 2^8\left(1-\frac{35}{8(4+1)}\right)=32=|C|>2^4.
\]
This gives equality for a poset outside the disjoint-chain setting.
\end{example}

\subsection{A projective-geometric family of extremal arrays}\label{sec:5.3}

We now use the subspace criterion to construct an infinite family of extremal arrays, that is, arrays attaining the BF bound~\eqref{eq:BF}.
The construction matches the points and lines of the projective plane $\PG(2,q)$.

\begin{theorem}\label{thm:projective}
Let $q$ be a prime power, let $s=q^2+q+1$, and let $P$ be the
disjoint union of $s$ chains of length two. There exists an
$\mathbb F_q$-linear code $C\subseteq\mathbb F_q^{2s}$ with $|C|=q^{2s-3}$, which is a $\POA(q^{2s-3},P,q,2q^2+q-1)$ attaining equality in
the dual Plotkin bound~\eqref{eq:dual-plotkin}.
\end{theorem}
\begin{proof}
Let $V=\mathbb F_q^3$.
It has $s=q^2+q+1$ one-dimensional subspaces and $s$ two-dimensional subspaces.
Every point lies on $q+1$ lines, and every line contains $q+1$ points. Hence, their bipartite incidence graph is $(q+1)$-regular, and it has a perfect matching. An explicit perfect matching is given in Remark~\ref{rem:cyclic}.
Let the matched flags be
\[
L_i\subset\Pi_i\le V,\ \ \dim L_i=1,\quad \dim\Pi_i=2,
\]
where $1\le i\le s$. Thus, every one-dimensional subspace occurs exactly once among the $L_i$, and every two-dimensional subspace occurs exactly once among the $\Pi_i$.
Choose $0\ne v_i\in L_i$ and $w_i\in\Pi_i\setminus L_i$, so that $\Pi_i=\langle w_i,v_i\rangle$.
Label the elements of $P$ so that the $i$-th chain is $2i-1\preP 2i$, and form
\[
H=(w_1\mid v_1\mid\cdots\mid w_s\mid v_s)\in\mathbb F_q^{3\times2s}.
\]
The vectors $v_i$ represent all projective points, so they span $V$. Let $C=\ker H$, then $H$ has rank three and $|C|=q^{2s-3}$.

For the $i$-th chain, we have $U_{2i-1}=\{2i-1,2i\}$ and $U_{2i}=\{2i\}$. Hence, $u=2$  and the two filter spaces over $\mathbb F_q$ are $V_{2i-1}=\Pi_i$ and $V_{2i}=L_i$.
Their weights are $c_{2i-1}=1$ and $c_{2i}=q$, respectively.
Each nonzero vector of $V$ lies in exactly $q+1$ of the spaces
$\Pi_i$ and in exactly one of the spaces $L_i$.
Its total weighted coverage is therefore $2q+1.$
By~\eqref{eq:degree},
\[
d=s\bigl((q^2-1)+(q^2-q)\bigr)=s(2q^2-q-1)=(q^3-1)(2q+1),
\]
where we used $s(q-1)=q^3-1$.
The parameters in Remark~\ref{rem:fq-linear}, with $k=3$, are
\[
\nu=\frac{d}{q^3-1}=2q+1,\ \
w_*=\frac{d+\nu}{q^u}=\frac{(2q+1)q^3}{q^2}=2q^2+q,
\]
and $1\le w_*<2s=n$.
Thus, the weighted spaces form a $\nu$-fold partition of $\mathbb F_q^3$, which is condition~(iv). By Remark~\ref{rem:fq-linear}, $C$ is a $\POA(q^{2s-3},P,q,w_*-1)$ of exact strength $w_*-1=2q^2+q-1$ attaining~\eqref{eq:BF}.
Since $P$ consists of $s$ chains with $\ell=2$ elements each, \eqref{eq:BF} is~\eqref{eq:dual-plotkin} by Corollary~\ref{cor:bf-chains}.
\end{proof}

\begin{remark}\label{rem:cyclic}
The matching can also be chosen explicitly. Let $\beta$ be a primitive element of $\mathbb F_{q^3}$.
View $\mathbb F_{q^3}$ as a three-dimensional
$\mathbb F_q$-space. Since $\mathbb F_q(\beta)=\mathbb F_{q^3}$, the elements $1,\beta,\beta^2$ are linearly independent over $\mathbb F_q$.
Put
\[
W=\langle1,\beta\rangle_{\mathbb F_q},\ \
L_i=\beta^i\mathbb F_q,\ \
\Pi_i=\beta^iW,
\]
where $0\le i<s$. Since $\beta$ has order $q^3-1=s(q-1)$, the element $\beta^s$ has order $q-1$ and generates $\mathbb F_q^\ast$. Hence, $\beta^{c}\in\mathbb F_q^\ast$ if and only if $s\mid c$.
If $L_i=L_j$ with $0\le i,j<s$, then $\beta^{i-j}\in\mathbb F_q^\ast$, so $i=j$. Thus, the $s$ spaces $L_i$ are distinct, and they are all the one-dimensional subspaces.
The spaces $\Pi_i$ are also distinct.
Suppose $\Pi_i=\Pi_j$ with $i\ne j$.
Then $\gamma W=W$ for
$\gamma=\beta^{i-j}\notin\mathbb F_q$.
Since $1\in W$, we have $\gamma\in W$, so $\gamma=b_0+b_1\beta$ with $b_0,b_1\in\mathbb F_q$ and
$b_1\ne0$.
Since $\gamma\beta=b_0\beta+b_1\beta^2\in W$ and $b_0\beta\in W$, we obtain $\beta^2\in W$.
This contradicts the independence of $1,\beta,\beta^2$.
Thus, the $s$ spaces $\Pi_i$ are all the two-dimensional subspaces, and $L_i\subset\Pi_i$ because $1\in W$.
Hence, the pairs $(L_i,\Pi_i)$ form the required matching.
Since $\beta\in W\setminus\mathbb F_q$, we may take $v_i=\beta^i\in L_i$ and $w_i=\beta^{i+1}\in\Pi_i\setminus L_i$, so the check-matrix blocks can be taken as $H_i=(\beta^{i+1}\mid\beta^i)$ with $0\le i<s.$
\end{remark}

\begin{example}
Let $q=2$, and take $\mathbb F_8=\mathbb F_2(\beta)$ with $\beta^3+\beta+1=0$.
Use the basis $(1,\beta,\beta^2)$.
The seven blocks $H_i=(\beta^{i+1}\mid\beta^i)$ with $0\leq i\leq 6$ give
\[
H=
\left(
\begin{array}{cc|cc|cc|cc|cc|cc|cc}
0&1&0&0&1&0&0&1&1&0&1&1&1&1\\
1&0&0&1&1&0&1&1&1&1&0&1&0&0\\
0&0&1&0&0&1&1&0&1&1&1&1&0&1
\end{array}
\right).
\]
Let $C=\ker H$.
Then $|C|=2^{14-3}=2048$. Each nonzero dual word has one block of weight 0, two of weight 1, and four of weight 2.
Its $P$-weight is therefore 10, and the code has exact strength 9 by Theorem~\ref{thm:additive-equality}.
Here $u=2$, $d=35$ and $\nu=5$, so
\[
2^{14}\left(1-\frac{35}{4\cdot10}\right)
=2048=|C|.
\]
\end{example}

The same finite-field description extends to longer chains. The following
proposition  gives, for every prime power $q$, every $k\ge2$, and every $1\le\ell\le k$, an explicit infinite
family of linear ordered orthogonal arrays \emph{attaining} the BF bound. It also determines the block weights of every nonzero dual word.

\begin{proposition}\label{prop:longer-chains}
Let $q$ be a prime power, let $k\ge2$ and $1\le\ell\le k$, and put
\[
 s=\frac{q^k-1}{q-1},\ \
 \nu=\sum_{j=1}^{\ell}j q^{j-1},\ \
 w=q^{k-\ell}\nu.
\]
Let $\beta$ be a primitive element of $\mathbb F_{q^k}$, and express
field elements as columns in a fixed $\mathbb F_q$-basis. Let $P$ be
the disjoint union of $s$ chains of length $\ell$, and form the matrix
\[
 H=(H_0\mid\cdots\mid H_{s-1}),\qquad
 H_i=(\beta^{i+\ell-1}\mid\cdots\mid\beta^i),
\]
where the coordinates of the block $H_i$ form the $i$-th chain in increasing order, as in Theorem~\ref{thm:projective}, so that the last coordinate of each block is the maximal element of its chain. The ordered weight of a block is the position of its last nonzero entry.
Then $C=\ker H$ is a
\[
 \POA(q^{\ell s-k},P,q,w-1)
\]
of exact strength $w-1$ attaining the BF bound. Moreover, every nonzero
word in $C^\perp$ has $[k-\ell]_q$ blocks of ordered weight zero, and $q^{k-\ell+j-1}$ blocks of ordered
weight $j$ for $1\le j\le\ell$.
\end{proposition}
\begin{proof}
The last columns $\beta^i$ represent all one-dimensional subspaces of
$\mathbb F_{q^k}$ over $\mathbb F_q$, as in Remark~\ref{rem:cyclic}, so $H$ has rank $k$.
Every nonzero word of its row space is obtained by applying
$x\mapsto\operatorname{Tr}_{q^k/q}(ax)$ to its columns, for some
$a\ne0$. For $0\le h\le\ell$, the last $h$ entries of block $i$ vanish
if and only if
\[
 \operatorname{Tr}_{q^k/q}(a\beta^j\beta^i)=0,
 \qquad 0\le j<h.
\]
Since $1,\beta,\ldots,\beta^{h-1}$ are linearly independent and the trace
pairing is nondegenerate, these are $h$ independent equations on the
variable $\beta^i$. Their solution space has dimension $k-h$ and
contains exactly $(q^{k-h}-1)/(q-1)$ projective points. Thus there are
$(q^{k-\ell}-1)/(q-1)$ zero blocks. For $1\le j\le\ell$, subtracting
the number of blocks whose last $\ell-j+1$ entries vanish from the number
of blocks whose last $\ell-j$ entries vanish gives $q^{k-\ell+j-1}$ blocks of ordered weight $j$.
Consequently every nonzero dual word has $P$-weight $w$.

Here $u=\ell$ and
\[
 d=s\sum_{h=1}^{\ell}(q^\ell-q^{\ell-h})
   =s\left(\ell q^\ell-\frac{q^\ell-1}{q-1}\right)
   =(q^k-1)\nu.
\]
It follows that $d/(q^k-1)=\nu$ and
$(d+\nu)/q^u=q^{k-\ell}\nu=w$.
The profile gives $1\le w\le \ell s$, so the parameter assumptions of the additive criterion hold. The asserted strength and equality now follow from
Theorem~\ref{thm:additive-equality} and Remark~\ref{rem:fq-linear}.
\end{proof}

For $k=3$ and $\ell=2$, Proposition~\ref{prop:longer-chains} recovers
Remark~\ref{rem:cyclic}, including the block counts $1,q,q^2$.
For $\ell=1$, the dual is the usual $q$-ary simplex code.
The trace representation used here is standard in the study of LFSR
sequences and their applications to ordered arrays; see
\cite[Propositions~1--3]{CMPS17}. The proposition applies that description
to the equality criterion above. Unlike Remark~\ref{rem:cyclic}, the proof does not
require the subspaces $\langle\beta^i,\ldots,\beta^{i+h-1}\rangle$ to be distinct.

\subsection{The least number of chains of length two}\label{sec:5.4}

Theorem~\ref{thm:projective} uses $q^2+q+1$ chains of length two. We now show that, for check matrices of rank three, fewer chains are possible only for $q=4$.

\begin{theorem}\label{thm:least-chains}
Let $q$ be a prime power. Among the $\mathbb F_q$-linear codes $C=\ker H$, with $H$ of rank three, that attain the bound~\eqref{eq:BF} on a disjoint union of $s$ chains of length two, the least possible value of $s$ is $q^2+q+1$ if $q\ne4$, and $14$ if $q=4$.
For $q=4$ and $s=14$ one can take the fourteen points of $\PG(2,4)$ outside the subplane $\PG(2,2)$, each together with the line of the subplane through it. This gives a $\POA(4^{25},P,4,23)$ of exact strength $23$.
\end{theorem}

\begin{proof}
Put $v=q^2+q+1$. Theorem~\ref{thm:projective} gives $s=v$, so let $0<s<v$.
As in the proof of Theorem~\ref{thm:projective}, let the $i$-th chain be $2i-1\preP 2i$ and write $H=(w_1\mid v_1\mid\cdots\mid w_s\mid v_s)\in\mathbb F_q^{3\times 2s}$.
If $C$ attains~\eqref{eq:BF} with strength $t$, then $w_*=t+1$, so Theorem~\ref{thm:additive-equality} applies in the form of Remark~\ref{rem:fq-linear}.
By~\eqref{eq:filter-ranks}, the columns $w_i$ and $v_i$ are linearly independent. Hence the two filter spaces of the $i$-th chain are the line $\Pi_i=\langle w_i,v_i\rangle$, with weight~$1$, and the point $L_i=\langle v_i\rangle$ on this line, with weight $q$.
For a point $x$ and a line $\Pi$ of $\PG(2,q)$, let $a_x$ be the number of indices $i$ with $L_i=x$, and let $b_\Pi$ be the number of indices $i$ with $\Pi_i=\Pi$. Condition~\textup{(iv)} says that
\begin{equation}\label{eq:pair-cover}
q\,a_x+\sum_{\Pi\ni x}b_\Pi=\nu\qquad\text{for every point } x.
\end{equation}
Summing over all points gives $s(2q+1)=v\nu$. Since $4v-(2q+1)^2=3$, we have $\gcd(v,2q+1)\in\{1,3\}$, so $s<v$ is possible only if $3\mid v$ and $s\in\{v/3,\,2v/3\}$.
If $s=v/3$, then $\nu=(2q+1)/3<q$, which contradicts~\eqref{eq:pair-cover} at a point with $a_x\ge1$.
Thus $s=2v/3$ and $\nu=2(2q+1)/3<2q$, so $a_x\le1$ for every $x$. Let $A$ be the set of the $s$ points $L_i$.

Now sum~\eqref{eq:pair-cover} over the $q+1$ points of a line $\Pi$. Every other line meets $\Pi$ in exactly one point, so $q|A\cap\Pi|+s+q\,b_\Pi=(q+1)\nu$, that is,
\[
|A\cap\Pi|+b_\Pi=\mu,\qquad\text{where }\mu=\frac{2(q+2)}{3}.
\]
The points $L_i$ with $\Pi_i=\Pi$ are $b_\Pi$ distinct points of $A\cap\Pi$. So $b_\Pi\le|A\cap\Pi|$, and therefore $b_\Pi\le\mu/2$.
Summing~\eqref{eq:pair-cover} over the points of $A$ gives $\sum_{\Pi}b_\Pi|A\cap\Pi|=s(\nu-q)=s\mu/2$. Since $|A\cap\Pi|=\mu-b_\Pi$ and $\sum_\Pi b_\Pi=s$, this means
\[
\sum_{\Pi}b_\Pi\Bigl(\frac{\mu}{2}-b_\Pi\Bigr)=0.
\]
Hence $b_\Pi\in\{0,\mu/2\}$ for every line $\Pi$, and the number of lines with $b_\Pi\ne0$ is
\[
\frac{2s}{\mu}=\frac{2v}{q+2}=2q-2+\frac{6}{q+2}.
\]
This is an integer only if $q=4$.

Let $q=4$, so that $s=14$ and $\nu=6$. The points of $\PG(2,4)$ with coordinates in $\mathbb F_2$ form a subplane $\PG(2,2)$ with seven points and seven lines. Each of these lines has two points outside the subplane, and any two of these lines meet in a point of the subplane. Hence each of the $21-7=14$ points outside the subplane lies on exactly one line of the subplane. We take these $14$ points as the points $L_i$, and for $\Pi_i$ we take the line of the subplane through $L_i$.
Then $b_\Pi=2$ for the seven lines of the subplane and $b_\Pi=0$ for the other lines. So the left-hand side of~\eqref{eq:pair-cover} is $3\cdot2=6$ at a point of the subplane and $4+2=6$ at a point outside it.
The $14$ points $L_i$ span $\mathbb F_4^3$, so $H$ has rank three. Here $n=28$, $q^u=16$, $d=14(2\cdot4^2-4-1)=378$ and $w_*=(d+\nu)/q^u=24$. By Theorem~\ref{thm:additive-equality} and Remark~\ref{rem:fq-linear}, $C=\ker H$ attains~\eqref{eq:BF}, has $4^{25}$ words and has exact strength~$23$.
\end{proof}

\begin{remark}\label{rem:ten-chains}
The codes of Theorems~\ref{thm:projective} and~\ref{thm:least-chains} are linear, so their sizes are powers of~$q$.
We give an example where the right-hand side of~\eqref{eq:dual-plotkin} is an integer divisible by $q^t$ and not a power of~$q$, and the bound is not attained.
Let $q=2$ and let $P$ be the disjoint union of ten chains of length two.
For $t=15$ the right-hand side of~\eqref{eq:dual-plotkin} is $7\cdot2^{15}$.
For fewer than ten binary chains of length two, this right-hand side is a power of two whenever it is a positive integer divisible by $2^t$.
We show that there is no $\POA(7\cdot2^{15},P,2,15)$.

Suppose that $C$ is such an array. By Theorem~\ref{thm:BF}, $C$ has no repeated rows.
The ten minimal elements of $P$ form a downset, so each choice of values at these ten coordinates occurs in exactly $7\cdot2^{5}=224$ rows of $C$.
The ten minimal elements together with any five maximal elements form a downset of size $15$.
Hence these $224$ rows, restricted to the ten maximal coordinates, are distinct and form an ordinary binary orthogonal array of strength five.
Marinova and Stoyanova~\cite{MarSto17} proved that there is no binary orthogonal array with $224$ rows, $10$ columns and strength 5.
\end{remark}

\section{Conclusion}\label{sec:6}

In this paper, we realized POAs as algebraic designs in a multigraph. The construction works for every
finite poset and every integer alphabet size $q\ge2$.
The same graph describes all strengths. We obtained Rao-type bounds using poset anticodes.
We also established a poset version of the BF bound and characterized equality in terms of completely regular codes.
This connection can be used to further study and
construct arrays attaining the BF bound, including cases
where the size of the array is not a prime power and hence
the array cannot be linear.
For example, the binary OA$(1536,13,2,7)$ attaining
the BF bound (also known as the dual Plotkin bound
in the case of ordinary orthogonal arrays) was first constructed by
Fon-Der-Flaass~\cite{FDF} in terms of
equitable $2$-partitions (equivalently, CR-$1$ codes).
For ternary examples, see~\cite{Goryainov-Krotov}.

For additive arrays over prime-power alphabets, we gave
equivalent equality conditions using one-weight dual codes
in the poset metric and subspace partitions.
A projective-geometric construction provides an infinite family of linear OOAs, for $q^2+q+1$ chains with two elements each, attaining the bound. Its finite-field form extends to chains of length $\ell$ over an extension of degree $k\ge\ell$, and gives the full block-weight distribution of every nonzero dual word.

Future work includes constructing arrays attaining the BF bound for other posets and deriving stronger bounds from the spectral framework.
Another question concerns arrays attaining the BF bound whose size is not a prime power.
For antichains such arrays exist, as mentioned above; see, for example,~\cite{FDF}.
For binary chains of length two, the first candidate parameters are excluded by Remark~\ref{rem:ten-chains}.
It would be interesting to consider the characterization of the posets for which such arrays exist.

\end{document}